\RequirePackage[leqno]{amsmath}
\documentclass{gtpart}
\usepackage{newtxtext}
\usepackage{etoolbox}
\usepackage[margin=1.2in]{geometry}
\usepackage{amssymb,amscd,mathtools,microtype,needspace}
\usepackage{tikz}
\usepackage{tikz-cd}
\usetikzlibrary{arrows}
\tikzset{>=latex}
\tikzset{inner sep=3pt}
\AddToHook{env/tikzcd/begin}{\mathsurround=0pt}
\AddToHook{env/tikzpicture/begin}{\mathsurround=0pt}
\renewcommand{\S}{\textsection}
\hypersetup{pdfstartview={FitBH null},
  pdftitle={On the limiting behavior of categorical enumerative invariants},
  pdfauthor={Andrei Caldararu, Bohan Fang, Junwu Tu}}
\allowdisplaybreaks[2]
\AtBeginDocument{\numberwithin{equation}{section}}

\makeatletter
\newcommand{\subsectiontitle}[1]{#1.}
\renewcommand{\subsection}{%
  \@startsection{subsection}{2}{\z@}%
    {-2.25ex plus -.6ex minus -.2ex}{-.75em}%
    {\normalfont\normalsize\bfseries\subsectiontitle}}

\newenvironment{runinresult}[2]{%
  \leavevmode\refstepcounter{theorem}%
  \def\@currentlabelname{#2}%
  \textbf{#1~\thetheorem}\stdspace(#2)\stdspace\slshape\ignorespaces
}{\par}
\makeatother

\newtheorem{theorem}{Theorem}[section]
\newtheorem{lemma}[theorem]{Lemma}
\newtheorem{proposition}[theorem]{Proposition}
\newtheorem{corollary}[theorem]{Corollary}
\newtheorem{introtheorem}{Theorem}

\newtheorem{introcorollary}[introtheorem]{Corollary}
\theoremstyle{definition}
\newtheorem{definition}[theorem]{Definition}
\theoremstyle{remark}

\newtheorem*{remark*}{Remark}

\newcommand{\Hom}{\operatorname{Hom}}
\newcommand{\Sym}{\operatorname{Sym}}
\newcommand{\OO}{\mathcal O}
\newcommand{\HH}{\mathrm{HH}}
\newcommand{\Gr}{\operatorname{Gr}}
\newcommand{\im}{\operatorname{im}}
\newcommand{\id}{\operatorname{id}}
\newcommand{\ord}{\operatorname{ord}}
\newcommand{\Ext}{\operatorname{Ext}}
\newcommand{\Tr}{\operatorname{Tr}}
\newcommand{\sgn}{\operatorname{sgn}}
\newcommand{\Perf}{\operatorname{Perf}}
\newcommand{\CC}{\mathcal{C}}
\newcommand{\PP}{\mathbb P}

\begin{document}

\title{On the limiting behavior of categorical enumerative invariants}
\author[Andrei C\u ald\u araru, Bohan Fang and Junwu Tu]
  {Andrei C\u ald\u araru\qquad Bohan Fang\qquad Junwu Tu}

\begin{abstract}
  We study B-model categorical enumerative invariants in one-parameter
  degenerations. On a projective strictly semistable model, suppose
  the volume form generates the relative dualizing line and the
  splitting extends on the logarithmic Hodge lattice. We prove that
  the invariants extend whenever all insertions lie in the logarithmic
  Hodge bundle.  

  For a transverse projective smoothing of a threefold with one node,
  assume the smooth fibers are strict Calabi--Yau. Given a flat,
  monodromy-stable symplectic opposite flag transverse to the limiting
  Hodge filtration, we prove extension for invariant insertions. This
  implies the conifold gap property in the vanishing-period coordinate
  for $g\ge2$.

  For the mirror quintic family, these two limiting behaviors enable
  explicit evaluation of the genus-one invariant, and determine the
  genus-two invariant up to two constants.
\end{abstract}

\maketitle

\section{Introduction}\label{sec:introduction}

Let $X$ be a smooth projective Calabi--Yau variety of dimension $d$.
A volume form $\Omega$ and a splitting $s$ of the noncommutative Hodge
filtration determine the {\sl categorical enumerative invariants (CEI for short)} of
$\Perf(X)$, the dg category of perfect complexes on $X$.
For $g\geq 0$, $n\geq 1$, and $2g-2+n>0$, the invariant takes $n$
descendants as arguments and returns a scalar
\[
  \big\langle \alpha_1\psi^{k_1},\ldots,\alpha_n\psi^{k_n}
       \big\rangle^{\Omega,s}_{g,n},
  \qquad
  \alpha_i\in\HH_\bullet(\Perf(X))[d],\quad k_i\geq 0 .
\]
Here $\Omega$ determines the Calabi--Yau class in negative cyclic
homology, and $s$ denotes a symplectic splitting of the nc-Hodge
filtration of $\Perf(X)$ (Definition~\ref{defi:splitting}). These
correlators arise from Costello's partition function~\cite{Costello}
and admit a graph sum expansion due to~\cite{CT}. The dependence of
the correlators on the Calabi--Yau class and splitting is compatible
with Morita equivalence \cite{Costello,CCT,CT,AT}.

When does a correlator extend across a singular fiber? In this paper
we make use of the graph sum expansion~\cite{CT} to analyze two types
of degenerations: semistable degeneration and nodal degeneration. The
former is crucial for proving modularity of invariants, which in turn
allows determining them from finitely many constraints.  The limiting
behavior of CEI in the latter degeneration implies the so-called
conifold gap property of the vacuum invariants, which provides a
number of such constraints.

\subsection{The semistable case}
Put $R=\C[[t]]$, $K=\C((t))$ and $S=\operatorname{Spec}R$. Let $X_K$
be a smooth projective, geometrically connected Calabi--Yau variety
of dimension $d>0$ over $K$. On a projective strictly semistable
model $f\colon X\to S$ of $X_K$, the total space $X$ is regular and the
special fiber $D=X_0$ is a reduced simple normal crossings divisor.
Let $\Omega^{\bullet,\log}_{X/S}$ be
the relative logarithmic de Rham complex of $(X,D)$ over $(S,0)$.
Its degree-$j$ cohomology
\[
  \mathcal H^j := \mathbb H^j(X,\Omega^{\bullet,\log}_{X/S})
\]
is a lattice in $H^j_{\mathrm{dR}}(X_K/K)$.
Its Hodge filtration $F^\bullet$ is induced by truncation in form degree
\cite{Steenbrink,IKN}. Under the Todd-twisted Hochschild--Kostant--Rosenberg
comparison of Section~\ref{sec:geometry}, the lattice of primary insertions, before the shift
by $d$, has degree-$m$ part
\[
  \bigoplus_{p-q=m}\Gr_F^p\mathcal H^{p+q}.
\]
An extending splitting lifts these graded classes to the Hodge filtration
on logarithmic de Rham cohomology and recovers the given symplectic
splitting on the generic fiber (Definition~\ref{def:split}).

\begin{introtheorem}[Theorem~\ref{th:main-semistable}]\label{th:intro-semistable}
Let $R'$ be the valuation ring of a finite extension $K'/K$.
Suppose $X_{K'}=X_K\times_K K'$ admits a projective strictly semistable model
$X/R'$ on which $\Omega$ generates $\omega_{X/R'}$. Assume that the homogeneous symplectic
splitting $s$ extends on this model. For every stable $(g,n)$ with
$n\geq 1$, every $k_i\geq 0$, and all primary insertions in the
graded Hodge lattice of the model, we have
\[
 \big\langle\alpha_1\psi^{k_1},\ldots,\alpha_n\psi^{k_n}
 \big\rangle^{\Omega,s}_{g,n}\in R'.
\]
For data defined over $K$, regularity
on the cover implies regularity over $R$. For a projective family
and data over the convergent local ring $\C\{t\}$, the corresponding
correlator is holomorphic at the origin.
\end{introtheorem}

For $g\geq2$, Theorem~\ref{th:intro-semistable} also gives regularity of the
dilaton-normalized vacuum
$F_g=(2g-2)^{-1}\langle[\Omega]\psi\rangle_{g,1}$.
Here $[\Omega]$ belongs to the top graded lattice
and $s([\Omega])=\Omega$ by Section~\ref{subsec:graph-formula}.

The main idea of the proof is to use the graph sum to bound the
pole order of a correlator in terms of $d$, $g$, $n$ and the
descendant orders $k_i$ alone (Lemma~\ref{lem:graph-pole}). The same
bound holds for every strictly semistable model satisfying the
hypotheses of Theorem~\ref{th:intro-semistable}.  After a base change
of arbitrary ramification degree $e$, we can again choose such a
model. By Morita invariance, the graph sum on this model computes the
pullback of the original correlator. A pole of order $a>0$ would
therefore have order $ea$ on the cover, contradicting the uniform
bound for large $e$.

Theorem~\ref{th:intro-semistable} immediately implies the modularity
of the CEI considered in~\cite{CT2} for any stable pair $(g,n)$. We refer to Corollary~\ref{cor:cei-elliptic} for a more precise statement.

\subsection{A threefold with one node}
Keep $R=\C[[t]]$ and $S=\operatorname{Spec}R$. Let $X\to S$ be the
base change of a transverse projective smoothing over $\C\{t\}$ of a
threefold $X_0$ with a single ordinary double point. Locally at the
node the equation is $x_1^2+x_2^2+x_3^2+x_4^2=t$. Assume that $X_K$
is a strict Calabi--Yau threefold, so $H^1(\OO_{X_K})=H^2(\OO_{X_K})=0$.
After the base change $t=\tau^2$
and blowup of the node, the pullback of a generator of the original
relative dualizing line vanishes to order two along the exceptional
divisor. Multiplication by $t^{-1}$ cancels this zero but introduces a
pole along the strict transform of $X_0$. Thus the volume hypothesis
of Theorem~\ref{th:intro-semistable} fails on this model.

Let $\mathcal H^3$ be the completion at $t=0$ of Deligne's canonical
extension of the middle de Rham bundle. Choose an $R$-generator
$\Omega$ of $F^3\mathcal H^3$. The splitting $s$ in middle degree
comes from a flat monodromy-stable symplectic opposite flag
$U_\bullet$ on the punctured disc. We require its limiting flag to satisfy
\[
 F^{p+1}_0\oplus U_{p,0}=\mathcal H^3_0\qquad(0\le p\le2).
\]
In all other degrees we take the diagonal Hodge splitting.

For each pair of de Rham and total degrees, sum the split lifts of
the corresponding terms of a descendant insertion in periodic cyclic
homology. The insertion is \emph{invariant} if each sum lies in the
$R$-span of the monodromy-invariant flat sections. By Picard--Lefschetz
\cite{SGA7II}, it suffices to test that each middle-degree sum has
zero period on the vanishing sphere $\delta$. We take this period
$R$-linearly on the completed lattice.

\begin{introtheorem}[Theorem~\ref{thm:main}]\label{th:intro-nodal}
Let $I_1,\ldots,I_n$ be invariant descendant insertions in the
extended Hodge lattice of the smoothing above. For every stable
$(g,n)$ with $n\geq1$, we have
\[
 \big\langle I_1,\ldots,I_n\big\rangle^{\Omega,s}_{g,n}\in R=\C[[t]].
\]
For convergent data the corresponding correlator is holomorphic at the origin.
\end{introtheorem}

In the nodal case, we choose a model in which the graph sum for
invariant insertions reduces to a single graph with one vertex and
no internal edges. Evaluated on integral representatives of the
insertions, this term involves only the relative cyclic $A_\infty$
structure, which is regular at $t=0$.
For invariant insertions of unshifted total degree one,
Theorem~\ref{thm:small-resolution} identifies the value of the correlator
at $t=0$ with the corresponding correlator on either small resolution
$\pi\colon Z\to X_0$. Each such $Z$ is a smooth proper algebraic space. 

In the convergent setting of Theorem~\ref{th:intro-nodal}, normalize
$\Omega$ by a nonvanishing flat period determined by $U_0$ and put
$t_c=\int_\delta\Omega$. Consider the insertion $I=[\nabla_{t_c\partial_{t_c}}\Omega]+[\Omega]\psi$. One may verify that $I$ is an
invariant section. For $g\ge2$ the divisor and dilaton equations give
\[
 (t_c\partial_{t_c}+2g-2)F_g^c=\langle I\rangle_{g,1}\in\C\{t_c\}.
\]
Lemma~\ref{lem:smooth-specialization} gives a meromorphic germ for $F_g^c$.
Since
\[
 (t_c\partial_{t_c}+2g-2)t_c^k=(k+2g-2)t_c^k,
\]
the only possible polar term is $a_g t_c^{2-2g}$. This proves the {\sl conifold gap property} of the vacuum invariants.

\Needspace{10\baselineskip}
\begin{introcorollary}[Corollary~\ref{cor:gap}]\label{cor:intro-gap}
In the convergent setting of Theorem~\ref{th:intro-nodal}, normalize
$\Omega$ by a nonvanishing flat period determined by $U_0$ and put
$t_c=\int_\delta\Omega$.
For $g\geq2$ the vacuum potential in this frame has the form
\[
  F_g^c=a_g\,t_c^{\,2-2g}+G_g(t_c),
  \qquad a_g\in\C,\quad G_g\in\C\{t_c\}.
\]
The constant term is the genus-$g$ categorical vacuum of either small
resolution,
\[
  G_g(0)=F_g^{Z,\Omega_Z,s_Z},
\]
where $\Omega_Z$ is induced by $\Omega|_{X_0}$ and $s_Z$ by the limiting
opposite flag.
\end{introcorollary}

On the Gromov--Witten side, in the local toric Calabi--Yau setting, the conifold gap property was proved in~\cite[Theorem~5.1]{FCCZ}
by topological recursion for one-node degenerations of mirror curves. Their bound on the Euler defect
$(2-2g)F_g^c-t\partial_t F_g^c$ in the vanishing period $t$
\cite[Theorem~4.6]{FCCZ} directly motivates the proof of Corollary~\ref{cor:intro-gap}. The conifold gap theorem for the quintic
family was recently proved in~\cite{CGYZ}, following earlier results on the
structure of higher genus invariants~\cite{GJRtwo,GJRstructure,CGLpoly,CGL}.

\subsection{Organization of the paper}
Section~\ref{sec:recall} reviews CEI and the graph sum formula. Section~\ref{sec:semistable} proves Theorem~\ref{th:intro-semistable}
using uniform pole bounds and ramified base change.
Section~\ref{sec:nodal} proves Theorem~\ref{th:intro-nodal}, compares
boundary values with invariants of small resolutions and derives the
conifold gap. Section~\ref{sec:mirror-quintic} compares splittings at
the three boundary points of the mirror quintic. Proposition~\ref{prop:mirror-genus-one}
computes the genus-one primary differential. Proposition~\ref{prop:mirror-genus-two}
determines the genus-two vacuum up to two constants.

\subsection{Acknowledgments}
The project was partially supported by the National Key Research and Development Program of China No. 2023YFA1009803.

\subsection{AI disclosure} This work involved extensive, multi-round interaction with AI (GPT-6.2 Astra) . Codex assisted with the writing. The authors verified the mathematical arguments and the final text.
\leavevmode\par % Replace this line with the disclosure text.

\section{Categorical enumerative invariants}\label{sec:recall}

In this section, we recall the construction of CEI and the graph sum formula, following~\cite{CT}. In the graph sum formula~\eqref{eq:cei}, the cyclic category supplies the vertices. The edge and leg operators involve a chain lift of
the splitting and a choice of homotopy.

\subsection{Surface operations and differential graded Lie algebras}\label{subsec:tcft-dgla}

Let $\CC$ be a strictly unital cyclic $A_\infty$-category over a field
$\Bbbk$ of characteristic zero, with finite-dimensional morphism spaces and
perfect cyclic pairings of parity $d$. We use homological grading,
$V[r]_k=V_{k-r}$, with $\Ext^i$ in degree $-i$. We denote the
shift map by $\sigma_r\colon V\to V[r]$. On a shifted mixed complex
both $b$ and $B$ acquire the factor $(-1)^r$. A subscript $\bullet$
denotes the full graded module. Write
\[
 L_\bullet=C_\bullet^{\mathrm{red}}(\CC)[d],\qquad
 H_\bullet=H_\bullet(L_\bullet,b)=\HH_\bullet(\CC)[d].
\]
The reduced Hochschild chains are formed from cyclically composable strings
of morphisms, normalized with respect to the units. A class in
$H^q(X,\Omega^p_X)$ on a smooth variety has Hochschild degree $p-q$
and degree $p-q+d$ in $H_\bullet$. The \emph{unshifted total degree}
of its $k$th descendant is $p-q-2k$. The Hochschild differential $b$
has degree $-1$ and the Connes
operator $B$ has degree $1$. With $|u|=-2$, the three associated complexes
are
\[
 L_{\bullet,+}=(L_\bullet[[u]],b+uB),\qquad
 L_\bullet^{\mathrm{Tate}}=(L_\bullet((u)),b+uB),\qquad
 L_{\bullet,-}=L_\bullet^{\mathrm{Tate}}/uL_{\bullet,+} .
\]
Represent $L_{\bullet,-}$ by $L_\bullet[u^{-1}]$, discarding positive
powers of $u$ after applying $b+uB$. Both $L_{\bullet,+}$ and
$L_{\bullet,-}$ include the constant mode.

\begin{theorem}[Topological Conformal Field Theory {\cite{Cos1,KS,WahWes,CCT}}]\label{thm:tcft}
Let $M^{\mathrm{fr}}_{g,k,\ell}$ be the moduli space of smooth genus-$g$
surfaces with $k$ incoming and $\ell$ outgoing marked points, equipped with
parametrized coordinate disks whose closures are pairwise disjoint. For
$k\geq1$ and $2g-2+k+\ell>0$, the combinatorial chain model acts by maps
\[
 \rho^\CC_{g,k,\ell}\colon
 C^{\mathrm{comb}}_\bullet(M^{\mathrm{fr}}_{g,k,\ell})
 \longrightarrow
 \Hom_{\Bbbk}(L_\bullet^{\otimes k},L_\bullet^{\otimes\ell})
\]
compatible with sewing. Here the action is written in the parity grading.
\end{theorem}

\begin{figure}[htbp]
\centering
\begin{tabular}{ccc}
\begin{tikzpicture}[baseline={([yshift=-0.4ex]current bounding box.center)},scale=0.36]
\draw [thick] (0,2) circle [radius=2];
\draw [thick] (-2,2) to (-0.6,2);
\draw [thick] (-0.8,2.2) to (-0.4,1.8);
\draw [thick] (-0.8, 1.8) to (-0.4, 2.2);
\draw [thick] (2,2) to (3.4,2);
\draw [thick] (3.2,2.2) to (3.6,1.8);
\draw [thick] (3.2, 1.8) to (3.6, 2.2);
\end{tikzpicture} &
\begin{tikzpicture}[baseline={([yshift=-0.4ex]current bounding box.center)},scale=0.36]
\draw [thick] (0,2) circle [radius=2];
\draw [thick] (2,2) to (-0.6,2);
\draw [thick] (-0.8,2.2) to (-0.4,1.8);
\draw [thick] (-0.8, 1.8) to (-0.4, 2.2);
\draw [thick] (2,2) to (3.4,2);
\draw [thick] (3.2,2.2) to (3.6,1.8);
\draw [thick] (3.2, 1.8) to (3.6, 2.2);
\end{tikzpicture} &
\begin{tikzpicture}[baseline={([yshift=-1.2ex]current bounding
      box.center)},scale=0.36] 
\draw [thick] (0,0) to (0,2);
\draw [thick] (-0.2, 1.8) to (0.2, 2.2);
\draw [thick] (0.2, 1.8) to (-0.2, 2.2);
\draw [thick] (0,0) to (-2,0);
\draw [thick] (0,0) to (2,0);
\draw [thick] (-2.2,0) circle [radius=0.2];
\draw [thick] (2.2,0) circle [radius=0.2];
\end{tikzpicture} \\[3pt]
$M$ & $\mathbb M$ & $2\widehat{\mathcal V}_{0,1,2}$
\end{tabular}
\caption{The Mukai annulus, its rotation, and the pair of pants.
Crosses mark incoming boundaries and small circles mark outgoing
boundaries. The factor of two records the normalization of the
string vertex.}\label{fig:vertices}
\end{figure}
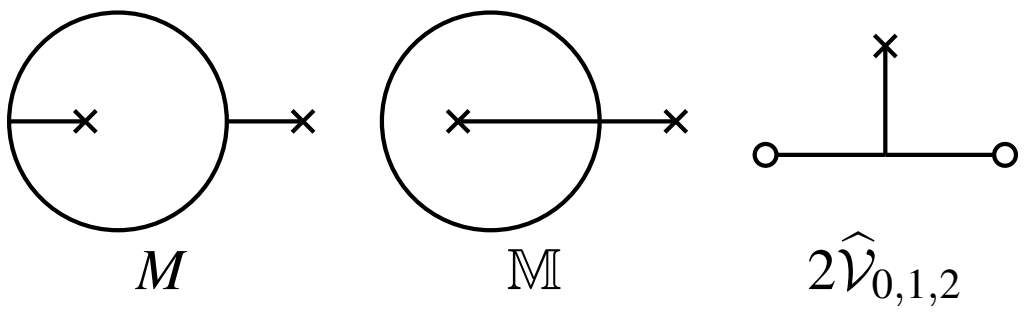

The two-input annulus $M$ in Figure~\ref{fig:vertices} gives the
chain-level Mukai pairing
\begin{equation}\label{eq:Mukai-graph}
 \mu(x,y)=\langle x,y\rangle_{\mathrm{Muk}}=\rho^\CC(M)(x,y).
\end{equation}
Rotating the first framing gives the degree-one chain $\mathbb M$ with action
\begin{equation}\label{eq:Thick-Mukai-graph}
 \rho^\CC(\mathbb M)(x,y)=\mu(Bx,y).
\end{equation}
Sewing an output to $M$ turns it into an input. Summing over all
choices gives $\iota$. Sewing two outputs of one surface to
$\mathbb M$ gives the twisted self-sewing $\Delta$ of type $(g,k,\ell)\mapsto(g+1,k,\ell-2)$.
Sewing two surfaces along $r$ outputs of one and $r$ inputs of the
other raises their total genus by $r-1$.

We use the surface Lie algebra of Sen and Zwiebach \cite{SenZwi}.
Following \cite[\S5]{CT}, let $hS$ denote the homotopy quotient by
rotations of the framings and permutations of the inputs and outputs.
With $\underline{\sgn}_\bullet$ the sign representation on the $k$
inputs shifted by $[-k]$, the differential graded Lie algebra of
surface chains is
\[
 \widehat{\mathfrak g}=
 \biggl(\!\bigoplus_{\substack{g,\ell\geq0,\ k\geq1\\2g-2+k+\ell>0}}
 C^{\mathrm{comb}}_\bullet(M^{\mathrm{fr}}_{g,k,\ell},
                         \underline{\sgn}_\bullet)_{hS}[2]\biggr)[[\hbar,\lambda]] .
\]
Its differential is the equivariant boundary plus $\iota+\hbar\Delta$.
The Lie bracket sums the skew-symmetrized $r$-fold twisted sewings, with
coefficient $\hbar^{r-1}/r!$ when all orderings of the $r$ sewings are
counted. The parameters $\hbar$ and $\lambda$ both have degree $-2$ on
surface chains. The powers of $\lambda$ record the negative Euler
characteristic.

\begin{theorem}[Combinatorial string vertex {\cite{CCT,CT}}]\label{thm:comb-mc}
There is a Maurer--Cartan element of degree $-1$ of the form
\[
 \widehat{\mathcal V}
   =\sum_{g,k,\ell}\widehat{\mathcal V}_{g,k,\ell}\,
                      \hbar^g\lambda^{2g-2+k+\ell}.
\]
It is unique up to gauge equivalence with the normalization that the
$(0,1,2)$ component is one half of the basic pair-of-pants graph with
one input and two outputs.
\end{theorem}

The algebraic counterpart of $\widehat{\mathfrak g}$ is the differential
graded Lie algebra
\begin{equation}\label{eq:hhat}
 \widehat{\mathfrak h}_\CC=
 \biggl(\bigoplus_{k\geq1,\,\ell\geq0}
 \Hom^c\!\left(\Sym^k(L_{\bullet,+}[1]),\Sym^\ell L_{\bullet,-}\right)[2]\biggr)
 [[\hbar,\lambda]] .
\end{equation}
Here $\Hom^c$ denotes $u$-adically continuous maps with bounded output
markings. An input $u^ix$ has marking $i$ and an output $u^{-j}y$ has
marking $j$ ($i,j\ge0$). For each coefficient of $\hbar^g\lambda^w$
we take the direct sum of Hom spaces over total input and output
markings $(a,c)$. This bounds $a+c$ without restricting rank.
For infinite-dimensional $L_\bullet$, input continuity alone would
allow unbounded output markings even on the constant input mode.

The differential is the Hom differential induced by $b+uB$,
together with the contractions $\iota$ and $\hbar\Delta$ from the two
annuli. The bracket is induced by twisted composition. These operations
preserve finite support. Indeed, $\iota$ exchanges an output for an
input of the same marking, $uB$ lowers total marking by one, and
twisted sewings use only constant modes.

Formula~\eqref{eq:hhat} gives the parity shifts. In the integer grading the input
shift is $[1-2d]$, the outer shift is $[2-2d]$, and the degree of
$\hbar$ on the algebraic side is $2d-2$ \cite[Appendix~A]{CT}.
We use this refinement in \eqref{eq:threefold-vertex-degree}.

The twisted equivariant surface action respects these operations,
giving a morphism of parity-graded differential graded Lie algebras
\begin{equation}\label{eq:rho-dgla}
 \rho^{\CC,\mathrm{tw}}\colon
 \widehat{\mathfrak g}\longrightarrow\widehat{\mathfrak h}_\CC .
\end{equation}
Write $\widehat\beta^\CC$ for the image of $\widehat{\mathcal V}$ and
$\widehat\beta^\CC_{g,k,\ell}$ for its component of type $(g,k,\ell)$.
Each surface chain is a finite sum of marked graphs. Each marking
selects one input coefficient or specifies one output mode
\cite[(2.20)]{ST}, so the image has the stated support.

To recover symmetric tensors from the operations with inputs, consider
Costello's Batalin--Vilkovisky algebra on $\Sym(L_{\bullet,-})$
\cite{Costello}. The operator $\Delta$ contracts two factors using the
rotated annulus. Its failure to be a derivation gives the Lie bracket on
$\mathfrak h_\CC=\Sym(L_{\bullet,-})[[\hbar,\lambda]][1]$, with integer
shift $[1-2d]$. The differential acts on the underlying symmetric
tensors as $b+uB+\hbar\Delta$, with the Lie grading and bracket
conventions of \cite[\S4.1]{CT}.
The scalars form a central subalgebra. Denote the
quotient by $\mathfrak h_\CC^+$.

\begin{lemma}[Koszul resolution {\cite[Lemma~4.4]{CT}}]\label{lem:iota}
Suppose that $\CC$ is smooth and proper and satisfies Hodge-to-de Rham
degeneration. Contraction of one output with an input defines a
quasi-isomorphism of differential graded Lie algebras
\begin{equation}\label{eq:iota-bar}
 \bar\iota\colon\mathfrak h_\CC^+\longrightarrow\widehat{\mathfrak h}_\CC .
\end{equation}
\end{lemma}

For a smooth proper $\Z$-graded dg category in characteristic zero,
degeneration follows from Kaledin's theorem \cite{Kal}. In the positive
$\lambda$-adic filtration, Lemma~\ref{lem:iota} identifies the gauge class
of $\widehat\beta^\CC$ with a unique gauge class in
$\mathfrak h_\CC^+$. Choose a representative $\beta^\CC$ there and a
Maurer--Cartan lift $\widetilde\beta^\CC$ to $\mathfrak h_\CC$
\cite[Lemma~7.2]{CT}. Two lifts of the same representative differ by
a central scalar series.
\[
 \begin{tikzcd}[column sep=large, row sep=small]
  & & \widehat{\mathfrak g}\arrow[d,"\rho^{\CC,\mathrm{tw}}"] \\
  \mathfrak h_\CC \arrow[r] & \mathfrak h_\CC^+
   \arrow[r,"\bar\iota","\sim"'] & \widehat{\mathfrak h}_\CC .
 \end{tikzcd}
\]
Starting from the string vertex, apply $\rho^{\CC,\mathrm{tw}}$ and
invert $\bar\iota$ on gauge classes.

\subsection{Splittings and the graph sum formula}\label{subsec:graph-formula}

For the pairings and scalar evaluations we use the conventions of
\cite[\S2.4 and (8.8)]{ST}. On Laurent monomials they read
\[
 \langle u^i x,u^j y\rangle_{\mathrm{hres}}
     =(-1)^i u^{i+j}\mu(x,y),\qquad
 \langle x(u),y(u)\rangle_{\mathrm{res}}
     =[u^1]\langle x(u),y(u)\rangle_{\mathrm{hres}} .
\]
In particular the residue pairs $L_{\bullet,-}$ with $uL_{\bullet,+}$.
The convention in \cite[\S3.2]{CT} puts the sign on the second
argument. Its higher residue series is obtained from ours by
substituting $-u$ for $u$ in the \emph{value}, so its residue is
the negative of ours. Thus for $a\in L_{\bullet,-}$ and
$y\in L_{\bullet,+}$ its contraction in the order $(uy,a)$ is
$(-1)^{|a||y|}\langle a,uy\rangle_{\mathrm{res}}$ in our convention.

For $\alpha=a_1\cdots a_n$ put $A=\sum_i|a_i|$ in
$\Sym^n L_{\bullet,-}$. In \eqref{eq:iota-bar} we use
$\bar\iota(\alpha)=(-1)^{|\alpha|_{\mathfrak h^+}}\iota(\alpha)$
\cite[\S\S4.2--4.3]{CT}, with $|\alpha|_{\mathfrak h^+}\equiv A+1$
modulo two. Thus, suppressing the input shift, we have
\[
 \bar\iota(\alpha)(y)=-
 \sum_{i=1}^n(-1)^{|a_i|\sum_{j>i}|a_j|}
 a_1\cdots\widehat a_i\cdots a_n
 \langle a_i,uy\rangle_{\mathrm{res}} .
\]
Indeed, moving the shifted input past $\alpha$ in $\iota$
contributes $(-1)^{(|y|+1)A}$. Moving $a_i$ to the front and
using the preceding conversion gives the displayed sign, since
$|y|\equiv|a_i|\pmod2$ in a nonzero term.

\begin{definition}[Symplectic splitting]\label{defi:splitting}
A symplectic splitting of the noncommutative Hodge filtration is a
degree-preserving section $s\colon H_\bullet\to H_\bullet(L_{\bullet,+})$ of reduction
modulo $u$ such that
\[
 \langle s(a),s(a')\rangle_{\mathrm{hres}}=\mu(a,a')
 \qquad (a,a'\in H_\bullet)
\]
as an identity of power series. Here $\mu$ also denotes the induced
Mukai pairing on homology.
\end{definition}

Put $H_{\bullet,-}=H_\bullet[u^{-1}]$. Extending $s$ by $u$-linearity gives the
identification of Fock spaces
\begin{equation}\label{diag:def}
 \Psi^s\colon
 \widehat{\Sym}_{\hbar}(H_{\bullet,-})[[\hbar,\lambda]]
 \xrightarrow{\ \sim\ }
 H_\bullet\!\left(\widehat{\Sym}_{\hbar}(L_{\bullet,-})[[\hbar,\lambda]],
                         b+uB+\hbar\Delta\right).
\end{equation}
Here the hat indicates localization at $\hbar$ followed by completion
in $\lambda$. The Maurer--Cartan equation for $\widetilde\beta^\CC$
makes $\exp(\widetilde\beta^\CC/\hbar)$ a cycle on the right of
\eqref{diag:def}.

\begin{definition}[Marked CEI]\label{def:main}
For the chosen scalar lift, set
\[
 \mathcal D_{\CC,s}=(\Psi^s)^{-1}[\exp(\widetilde\beta^\CC/\hbar)].
\]
For $n\geq1$ and $2g-2+n>0$, the connected tensor
$F^{\CC,s}_{g,n}\in\Sym^n H_{\bullet,-}$ is the component of symmetric degree $n$
in the coefficient of $\hbar^g\lambda^{2g-2+n}$ in
$\hbar\log\mathcal D_{\CC,s}$. The cyclic structure, suppressed in the
superscript, is the one determined by the chosen Calabi--Yau class.
\end{definition}

Adding a scalar series $c$ of positive $\lambda$-order to the lift
multiplies $\mathcal D_{\CC,s}$ by $\exp(c/\hbar)$, hence adds $c$
to $\hbar\log\mathcal D_{\CC,s}$. Thus $F^{\CC,s}_{g,n}$ is
independent of the scalar lift for $n\ge1$.

At chain level one chooses a lift
$S=\id+\sum_{j\geq1}u^j S_j$ of $s$, satisfying
$(b+uB)S=Sb$ \cite[Lemma~7.4]{CT}.
Extend $S$ to Laurent series by $u$-linearity. On $L_{\bullet,-}$
discard positive modes after applying $S$ or its formal inverse.
The lift gives a trivialization
\begin{equation}\label{eq:trivialization}
 \mathcal K^S\colon\mathfrak h_\CC\longrightarrow
                 \mathfrak h_\CC^{\mathrm{triv}}
\end{equation}
by an $L_\infty$ quasi-isomorphism. The target has differential
$b+uB$ and zero bracket \cite[\S7]{CT}. To express the result in
$H_{\bullet,-}$ one must also undo the change of coordinates on the external
outputs. Thus the positive symmetric-degree part of
\begin{equation}\label{eq:explicit-formula}
 \bigl[(S^{-1})_*\mathcal K^S_*(\widetilde\beta^\CC)\bigr]
\end{equation}
is $\sum F_{g,n}^{\CC,s}\hbar^g\lambda^{2g-2+n}$, summed over stable
pairs with $g\geq0$ and $n\geq1$.

The corresponding trivialization on the Koszul resolution computes the
marked tensors directly from $\widehat\beta^\CC$. A partially directed
stable graph $\mathbb G$ is a connected graph with a genus at each
vertex, a partition of its legs into inputs and outputs, a set of
oriented internal edges, and a spanning tree $T$. Each vertex $v$
satisfies $2g(v)-2+\operatorname{val}(v)>0$ and has an incoming
half-edge. The directed edges form an acyclic directed graph. The total
genus is $b_1(\mathbb G)+\sum_vg(v)$. An undirected edge joins two
output half-edges. The tree can contain either kind of edge
\cite[Definition~8.2]{CT}.

For $n\geq1$, let $\Gamma((g,1,n-1))$ denote the isomorphism classes of
these graphs with one incoming leg and $n-1$ unnumbered outgoing legs.
In the signed contraction convention of \cite[Theorem~2.5]{ST}, the graph sum formula is
\begin{equation}\label{eq:cei}
 \bar\iota(F^{\CC,s}_{g,n}) =
 \left[
 \sum_{\mathbb G\in\Gamma((g,1,n-1))}
 \frac{\operatorname{wt}(\mathbb G)}
      {|\operatorname{Aut}(\mathbb G)|}\,
 \rho_{\mathbb G}^{\CC,\mathrm{tw}}
 \right].
\end{equation}
The brackets denote $b$-homology after trivialization. The weight is
defined by edge contraction in \cite[\S8.3]{CT}. For a graph with
$m$ vertices, $\rho_{\mathbb G}^{\CC,\mathrm{tw}}$ includes the factor
$(-1)^{m-1}$ multiplying the sign-diagram composition in
\cite[Theorem~9.1]{CT}. Each of the $m-1$ tree contractions contributes
one such minus sign from the shifted bracket on odd vertices
\cite[\S8.1]{CT}.
In $\rho_{\mathbb G}^{\CC,\mathrm{tw}}$
we assign $\widehat\beta^\CC_{h,k,\ell}$ to each genus-$h$ vertex with
$k$ inputs and $\ell$ outputs. We project
its inputs to the graded symmetric power and assign its outputs to the
half-edges by summing over all $\ell!$ permutations with Koszul signs
\cite[\S\S7.3, 8.4]{CT}. The incoming leg carries $S$ and each outgoing
leg carries $S^{-1}$ on $L_{\bullet,-}$. We project the remaining outputs
to $\Sym^{n-1}L_{\bullet,-}$.

To specify the internal edges, write $\tau_{\geq1}$ for projection
onto $uL_\bullet[[u]]$ along the nonpositive modes, and set
\begin{align*}
 F(x)&=-u^{-1}S\tau_{\geq1}S^{-1}(x),&
 \Theta(x)&=B x_0,\\
 H(x,y)&=-\langle S\tau_{\geq1}S^{-1}(x),y\rangle_{\mathrm{res}},&
 H^{\mathrm{sym}}(x,y)&=
 \tfrac12\bigl(H(x,y)+(-1)^{|x||y|}H(y,x)\bigr).
\end{align*}
Here $x,y\in L_{\bullet,-}$ are taken in their nonpositive representatives, and
$x_0$ is the constant mode. The minus sign in $H$ gives the component
sign $-(-1)^{j+1}=(-1)^j$ against $u^{-j}y_0$, as in
\cite[(2.39)]{ST}. The operator $F$ is a homotopy for $\Theta$.
Homological symplecticity gives a scalar homotopy $\delta$ with
$[b+uB,\delta]=H-H^{\mathrm{sym}}$ \cite[Lemma~7.7]{CT}. A directed edge carries $F$ in the spanning tree $T$ and $\Theta$ outside it.
An undirected edge carries $\delta$ in $T$ and $H^{\mathrm{sym}}$ outside it.

\section{Semistable degenerations}\label{sec:semistable}

At a crossing we compare ordinary Hochschild chains with logarithmic
forms. Bounds on the homology of the comparison cone and its finite
$u$-truncations control the denominators in the graph sum formula.

\subsection{Geometric input}\label{sec:geometry}

Write $S=\operatorname{Spec}R$, where $R=\C[[t]]$ and $K=\C((t))$.
Let $f\colon X\to S$ be projective and flat with smooth generic fiber $X_K$ of dimension
$d>0$. On a strictly semistable model the total space is regular and $D=X_0$ is a
reduced simple normal crossings divisor. At a point where $r$ branches meet there is an
\'etale chart over $S$
\begin{equation}\label{eq:semistable-chart}
 U\longrightarrow
 \operatorname{Spec} R[x_1,\ldots,x_r,z_1,\ldots,z_{d+1-r}]
                  /(x_1\cdots x_r-t).
\end{equation}
Put the divisorial log structures on $(X,D)$ and $(S,0)$. The relative logarithmic
cotangent bundle $\Omega^{1,\log}_{X/S}$ has generators $e_i=d\log x_i$ and
$dz_\alpha$, subject to $\sum_i e_i=0$. In particular it has rank $d$ and determinant
$\omega_{X/S}$. A volume form on $X_K$ extends to a generator of
$\omega_{X/S}$ precisely when it has order zero along every component of $D$.

For the relative log de Rham complex
$\Omega^{\bullet,\log}_{X/S}=(\bigwedge^\bullet\Omega^{1,\log}_{X/S},d_{\mathrm{dR}})$, set
\begin{equation}\label{eq:log-de-rham-lattice}
 \mathcal H^j := \mathbb H^j(X,\Omega^{\bullet,\log}_{X/S}).
\end{equation}
Restriction to the generic fiber identifies
$\mathcal H^j\otimes_R K$ with $H^j_{\mathrm{dR}}(X_K/K)$.
The inclusion of the subcomplex of forms of degree at least $p$ defines
\[
 F^p\mathcal H^j =
 \im\!\left(
   \mathbb H^j(X,\Omega^{\ge p,\log}_{X/S})
   \longrightarrow \mathcal H^j
 \right).
\]
For a family over a complex disc, semistable comparison identifies
$\mathcal H^j$ with the completed stalk at the origin of Deligne's
canonical extension of the Gauss--Manin bundle on the punctured disc.
Its logarithmic connection has nilpotent residue \cite{Steenbrink}.

In \eqref{eq:semistable-chart} the map on characteristic monoids is
the diagonal $\mathbb N\to\mathbb N^r$. Thus $f$ is log smooth and exact
and the base has free characteristic monoids.
It follows that the logarithmic Hodge-to-de Rham spectral sequence degenerates at
$E_1$ and its terms are finite free over $R$
\cite[Theorem~7.1 and Corollary~7.2]{IKN}. In particular $\mathcal H^j$ is a
finite free $R$-lattice in $H^j_{\mathrm{dR}}(X_K/K)$. Grouping the
$E_1$-terms by homological degree $i=p-q$ gives the lattice of primary insertions
(before the shift by $d$),
\[
 G_i:=\bigoplus_{p-q=i}H^q(X,\Omega^{p,\log}_{X/S})
       \cong\bigoplus_{p-q=i}\Gr_F^p\mathcal H^{p+q}.
\]

To compare splittings on $X_K$, we use Kontsevich's Todd-twisted
Hochschild--Kostant--Rosenberg isomorphism $\widetilde J$ on negative
cyclic homology and its reduction $J_*$ on Hochschild homology.
Each is the corresponding HKR map followed by cup product with
$\sqrt{\operatorname{td}(T_{X_K/K})}$ \cite{TuComparison}.
They fit into the commutative square
\[
\begin{tikzcd}[column sep=large,row sep=1.5em]
 \mathrm{HC}^{-}_i(X_K/K)
   \arrow[r,"{u=0}"] \arrow[d,"\widetilde J"',"\sim"]
   & \HH_i(X_K/K) \arrow[d,"J_*"',"\sim"] \\
 \displaystyle\bigoplus_{2p-j=i} F^p H^j_{\mathrm{dR}}(X_K/K)
   \arrow[r,two heads,"\mathrm{quot.}"]
   & \displaystyle\bigoplus_{2p-j=i} \Gr_F^p H^j_{\mathrm{dR}}(X_K/K).
\end{tikzcd}
\]
In the $p$th summand the coefficient of $u^k$ has form degree $p+k$,
so reduction modulo $u$ gives the quotient by $F^{p+1}$
\cite[Theorem~3.3]{WeibelHodge}. The degree-$2r$ component of the Todd
factor shifts $(p,j)$ to $(p+r,j+2r)$ and commutes with this quotient.
Here $0\le j\le 2d$ and $F^p\mathcal H^j=\mathcal H^j$ for $p\le0$.

The map $\widetilde J$ identifies the higher residue pairing with the signed
de Rham trace pairing and, at $u=0$, the Mukai pairing with the induced
trace pairing on Hodge cohomology
\cite[Theorem~0.1(1) and Remark~0.3, arXiv version]{TuComparison}.
The identity holds over $K$ by descent to a finitely generated subfield
over $\mathbb Q$ and comparison after embedding that subfield in $\C$.
Thus $\widetilde J\,s\,J_*^{-1}$ is the geometric section corresponding
to a symplectic splitting $s$.

For a \emph{strict} Calabi--Yau threefold,
$H^1(\OO)=H^2(\OO)=0$. Hodge symmetry and duality give
$H^1=H^5=0$ and only diagonal Hodge types in even cohomology.
Thus the even Hochschild homology is concentrated in degree zero,
where a homogeneous lift is unique since $\HH_{2k}=0$ for $k>0$.
The odd part comes entirely from $H^3$. Hence the remaining choice
of a homogeneous symplectic splitting is precisely a symplectic
opposite flag in middle cohomology
\cite[\S7.2, Theorem~7.3 and Lemmas~7.4--7.5]{ST}.

\Needspace{7\baselineskip}
\begin{definition}[Extension of a splitting]\label{def:split}
A homogeneous symplectic splitting $s$ on $X_K$ in the sense of
Definition~\ref{defi:splitting} \emph{extends} if, for every $i$,
$\widetilde J\,s\,J_*^{-1}$ is induced by an $R$-linear section of
\[
 \bigoplus_{2p-j=i} F^p\mathcal H^j \twoheadrightarrow G_i .
\]
We also denote these sections by $s$.
\end{definition}

A splitting preserving de Rham degree gives sections of
$F^p\mathcal H^j\to\Gr_F^p\mathcal H^j$. For a flat monodromy-stable
opposite flag $U_\bullet$ on the punctured disc, take its Deligne extension.
If $\mathcal H^j_0=F^{p+1}_0\oplus U_{p,0}$ for every $p$,
Nakayama's lemma gives the isomorphisms
\[
 F^p\mathcal H^j\cap U_p\xrightarrow{\ \sim\ }\Gr_F^p\mathcal H^j .
\]
Their inverses give the sections.

\begin{lemma}[Relative cyclic model]\label{lem:open}
Let $f\colon X\to S$ be flat, projective and Gorenstein of pure relative dimension
$d>0$, with smooth geometrically connected generic fiber. Assume that $\Omega$ trivializes
$\omega_{X/S}$ and that $H^i(X,\OO_X)$ is free over $R$ and
commutes with base change for every $i$. Then $\Perf(X)$ has a perfect generator
whose derived endomorphisms admit a strictly unital cyclic $A_\infty$ model $\mathcal A$ on
a finite free graded $R$-module. Its generic Calabi--Yau class is
specified by $\Omega$. The model, its trace pairing and its inverse,
and the resulting string vertices and Mukai pairing specialize to
those of a cyclic model for the restricted generator on $X_0$.
\end{lemma}
\begin{proof}
As in Shen--Tu \cite[proof of Lemma~7.1]{ST}, take the generator
$E=\bigoplus_{a=0}^N\OO_X(-a)$ for a sufficiently positive embedding
$X\subset\PP_R^N$. By Serre vanishing, relative duality and the hypothesis
on the zero twist, $\Ext^*(E,E)$ is finite free and commutes with base change.

On a cover by $d+1$ affine hyperplane complements, the Thom--Whitney
model \cite{Meazzini} carries the graded trace
$(-1)^{d(d+1)/2}\Tr_f(\Omega\,\operatorname{tr}(-))$ in degree $d$,
which represents $\Omega$ on $X_K$ by the comparison above.
Strictly unital transfer \cite[Proposition~6.4]{Letz} gives a unital
strong homotopy inner product on $\Ext^*(E,E)$. The unital Darboux
construction of Amorim--Tu \cite[proof of Proposition~3.9]{AT} works
over $R$ since at each arity one need only invert positive integers
and the perfect Serre pairing. The trace commutes with base change,
so the cyclic model and all graph contractions specialize to $X_0$.
\end{proof}

\subsection{Pole bounds on a semistable model}\label{sec:pole-bounds}

Throughout this subsection $X/S$ is a projective strictly semistable
model of a smooth geometrically connected Calabi--Yau variety $X_K$.
We assume that $\Omega$ generates $\omega_{X/S}$ and that the
homogeneous symplectic splitting $s$ extends in the sense of
Definition~\ref{def:split}.

Let $C_\bullet$ denote the derived global sections of the ordinary Hochschild
chains of $X$ over $S$. Place the relative logarithmic $a$-forms
in homological degree $a$, with zero differential and with $d_{\mathrm{dR}}$
as the mixed operator. The comparison with these forms and its cone $Q_\bullet$
fit into the triangle of mixed complexes
\[
 C_\bullet\xrightarrow{q}
 \mathbf R\Gamma\!\left(X,
       \bigoplus_{a=0}^d\Omega^{a,\log}_{X/S}[a]\right)
 \longrightarrow Q_\bullet\longrightarrow C_\bullet[1].
\]
On affine charts $q$ is the normalized HKR map followed by passage to
logarithmic forms. It sends $a_0[a_1|\cdots|a_p]$ to
$a_0\,da_1\wedge\cdots\wedge da_p/p!$ and intertwines $B$ with
$d_{\mathrm{dR}}$ \cite[\S3, (3.2)]{WeibelHodge}. The maps commute
with restriction and are quasi-isomorphisms on the smooth generic fiber.

We use the untwisted HKR coordinates given by $q$. The degree-$2r$
component of $\sqrt{\operatorname{td}((\Omega^{1,\log}_{X/S})^\vee)}$
lies in $F^r\mathcal H^{2r}$ and restricts to the corresponding component
on $X_K$. Cup product with this square root thus preserves the summed
filtered lattices and their graded quotients. So does its inverse,
since the degree-zero term is $1$. Conjugation therefore preserves
the integrality of the section in Definition~\ref{def:split}.

For a mixed complex $M_\bullet$ write
\[
 J_m M_\bullet=(M_\bullet[u]/(u^m),b+uB)
\]
for its truncation through order $m-1$.

\begin{lemma}[Annihilator of the comparison cone]\label{lem:ann}
In every homological degree $i$ and for every $m\ge1$,
\begin{equation}\label{eq:ann}
                 t^d H_i(Q_\bullet,b)=0,\qquad t^{dm}H_i(J_m Q_\bullet)=0.
\end{equation}
\end{lemma}
\begin{proof}
First work on an affine chart \eqref{eq:semistable-chart} with ring $A$.
We identify the map $q$ on the underlying $b$-complex. Take a
simplicial polynomial resolution of $A$ over $R$. Its augmentation
induces a quasi-isomorphism on total Hochschild chains, as one sees
in each tensor length by flatness of $A$ over $R$. Applying normalized
HKR in each simplicial degree gives the decomposition into shifted
derived exterior powers of the cotangent complex
\cite[Theorem~3.1.3]{BF}. By naturality under augmentation, the map
in weight $p$, before the shift $[p]$, is
\[
 \mathbf L\!\bigwedge^p\mathbb L_{A/R}
   \longrightarrow H^0\!\left(\mathbf L\!\bigwedge^p\mathbb L_{A/R}\right)
    =\Omega^p_{A/R}\longrightarrow\Omega^{p,\log}_{A/R}.
\]
With the normalized HKR map, the first arrow is the projection to
ordinary forms.

Put $f=x_1\cdots x_r-t$ and $v_i=\prod_{j\ne i}x_j$.
In the Koszul resolution of the hypersurface a generator $\theta$
has differential $f$. Its relative differential $d\theta$ represents
the conormal generator in the cotangent complex, mapping to
$df=\sum_i v_i\,dx_i$. This description pulls back along the
\'etale chart. After the HKR shifts, write $\eta$ for the shifted
$d\theta$, with sign chosen so that the model is
\[
 A[\eta]\otimes_A\bigwedge_A(\epsilon_1,\ldots,\epsilon_r,dz_\alpha),
 \qquad b\eta=v:=\sum_i v_i\epsilon_i .
\]
Here $|\eta|=2$, $|\epsilon_i|=|dz_\alpha|=1$, and $b$ vanishes on
the exterior generators. Projection kills $\eta$ and sends
$\epsilon_i$ to $dx_i$. Passage to log forms sends $dx_i$ to $x_i e_i$
and fixes $dz_\alpha$. In particular $q(v)=t\sum_i e_i=0$.

Use $e_r=-\sum_{i<r}e_i$ to write a basis of the relative logarithmic
forms. On its elements, with $I\subseteq\{1,\ldots,r-1\}$, define
\[
 \ell(e_I\wedge dz_J)=
       \Big(\prod_{k\notin I,\ 1\le k\le r}x_k\Big)\epsilon_I\wedge dz_J.
\]
Then $q\ell=t\,\id$ and $b\ell=0$. For example, on $xy=t$ the lift of $t\,d\log x$ is
$y\,dx$. To evaluate the other composite let $\iota_r$ contract with the vector dual to
$\epsilon_r$ and set
\[
 \kappa(\eta^a w)=\frac{x_r}{a+1}\eta^{a+1}\iota_r w
 \quad (a\ge0,\ w\text{ an exterior form}).
\]
We claim that
\begin{equation}\label{eq:h}
                  q\kappa=0,\qquad b\kappa+\kappa b=t\,\id-\ell q .
\end{equation}
The factor $\eta$ gives $q\kappa=0$. For $a>0$ we have $q(\eta^aw)=0$ and
\[
 (b\kappa+\kappa b)(\eta^aw)
 =x_r\eta^a\big(v\wedge\iota_rw+\iota_r(v\wedge w)\big)=t\eta^a w .
\]
For $a=0$, write $w=w_0+\epsilon_r\wedge w_1$ with
$\iota_r w_0=\iota_r w_1=0$. Since $\ell q(w_0)=tw_0$, substituting
$e_r=-\sum_{i<r}e_i$ gives
\[
 \begin{aligned}
 \ell q(\epsilon_r\wedge w_1)
    &=-x_r\sum_{i<r}v_i\epsilon_i\wedge w_1,\\
 tw-\ell q(w)&=x_r v\wedge w_1=b\kappa(w).
 \end{aligned}
\]
For the cone differential $\partial(y,x)=(qx,-bx)$, \eqref{eq:h} now
shows that $(y,x)\mapsto(0,\ell y-\kappa x)$ is a null-homotopy of
multiplication by $t$.

The cone's homology sheaves are thus killed by $t$. They are coherent
by the local model and supported on the crossing locus of dimension at
most $d-1$. A finite affine cover bounds the \v Cech direction, so the
local-to-global spectral sequence converges in each degree.
Grothendieck vanishing \cite[Tag~02UZ]{StacksStein} leaves at most $d$
columns from $E_2$ onwards. Since $t$ kills each graded piece, $t^d$
kills $H_i(Q_\bullet,b)$. The $m$ graded pieces of the $u$-adic filtration
of $J_mQ_\bullet$ are shifts of $(Q_\bullet,b)$, giving the exponent $dm$.
\end{proof}

The degree-zero Hodge column gives the hypothesis on $H^i(X,\OO_X)$ in
Lemma~\ref{lem:open}. By Morita invariance and the trace isomorphism
of \cite[Theorem~4.7]{ChenTu}, the reduced Hochschild complex
$C_\bullet(\mathcal A/R)$ represents the ordinary chains of $X/S$
in the derived category of mixed complexes. We henceforth use this
degreewise free model for $C_\bullet$.
Write $C_{\bullet,K}=C_\bullet\otimes_R K$.
Since $q_*\colon H_\bullet(C_\bullet,b)\to G_\bullet$ is an isomorphism
over $K$ and $G_\bullet$ is free, its kernel is precisely the torsion.
The long exact sequence of the cone and Lemma~\ref{lem:ann} give
\begin{equation}\label{eq:lattices}
 t^dG_\bullet\subseteq \im(q_*)\subseteq G_\bullet,\qquad
 t^d H_\bullet(C_\bullet,b)_{\mathrm{tors}}=0 .
\end{equation}
For a map of generic fibers of lattices write $\rho(f)\le a$ if multiplication by $t^a$
makes it integral. Under composition or tensor product the bounds add. For a sum one may
take the largest bound.

\begin{lemma}[Contraction of the ordinary chains]\label{lem:contraction}
There is an $R$-linear chain projection $\pi\colon C_\bullet\to C_\bullet$
whose image consists of cycles. The map $a\mapsto q_*[a]$ identifies
$\im(\pi)$ with $\im(q_*)$. On $C_{\bullet,K}$ there is a degree-one homotopy $h$ satisfying
\[
 bh+hb=\id-\pi,\qquad \rho(h)\le d .
\]
Every element of $G_\bullet$ has an ordinary cycle representative in
$t^{-d}\im(\pi)\subset C_{\bullet,K}$.
\end{lemma}
\begin{proof}
Let $Z=\ker b$ and let $T\subseteq Z$ consist of cycles representing
torsion classes. Both $Z/T\cong\im(q_*)$ and $\im b$ are degreewise free
over $R$. Choose a complement to $T$ in $Z$ and a complement $Y$ to $Z$
in $C_\bullet$. Projection $\pi$ onto the first complement gives
\[
 C_\bullet=\im(\pi)\oplus T\oplus Y,\qquad
 b\colon Y\xrightarrow{\ \sim\ }\im b
\]
with $b$ of degree $-1$.
By \eqref{eq:lattices}, $t^d T\subseteq\im b\subseteq T$. Thus
$b\colon Y_K\to T_K$ is an isomorphism. Define $h$ to be its inverse on
$T_K$ and zero on the other two summands after base change to $K$.
Then $bh+hb=\id-\pi$ on $C_{\bullet,K}$,
and $t^d h(T)\subseteq Y$ gives the bound. Finally, for $\alpha\in G_\bullet$
choose $a\in\im(\pi)$ with $q_*[a]=t^d\alpha$. The cycle $t^{-d}a$ represents
$\alpha$ over $K$.
\end{proof}

Fix $m\ge2$ and write $d_u=b+uB$. A chain representative of the splitting
may depend on $m$. We need a pole bound only through order $m-1$.

\begin{lemma}[Prescribed cyclic jet]\label{lem:jet-lift}
For each element $a$ of a homogeneous $R$-basis of $\im(\pi)$ there is a representative
$w(a)=\sum_{q\ge0}u^qw_q(a)$ of $s_K([a])$ in $(C_{\bullet,K}[[u]],d_u)$ such that
\[
                 w_0(a)=a,\qquad
                 t^{d(m+1)}w_q(a)\in C_\bullet\quad(0\le q<m).
\]
\end{lemma}
\begin{proof}
Put $i=|a|$. In the summand of de Rham degree $j=2p-i$, reduction
modulo $u^m$ keeps the forms of degrees $p$ through $p+m-1$.
The resulting quotient of filtered de Rham complexes computes
$F^p\mathcal H^j/F^{p+m}\mathcal H^j$ by $E_1$-degeneration.
Setting $u=0$ gives a map between the exact sequences of the comparison cone,
\[
\begin{tikzcd}[column sep=large,row sep=large]
 H_i(J_mC_\bullet) \arrow[r,"{q_*}"] \arrow[d]
   & \displaystyle\bigoplus_{2p-j=i}
       F^p\mathcal H^j/F^{p+m}\mathcal H^j \arrow[r] \arrow[d]
   & H_i(J_m Q_\bullet) \arrow[d] \\
 H_i(C_\bullet,b) \arrow[r,"{q_*}"'] & G_i \arrow[r] & H_i(Q_\bullet,b).
\end{tikzcd}
\]
The image under $q_*$ of the jet of $s_K([a])$ in the upper middle
term over $K$ is integral by Definition~\ref{def:split} and the change
of HKR coordinates above. By Lemma~\ref{lem:ann} its $t^{dm}$-multiple
maps to zero on the right, hence lifts on the left. Dividing a cycle
representing this lift by $t^{dm}$ gives a jet $z$ with coefficients
in $t^{-dm}C_\bullet$. By commutativity and the section property,
$q_*[z_0]=q_*[a]$. The lower comparison is an isomorphism over $K$,
so $z_0-a$ is a boundary there. Applying the contraction gives
\[
 v=h(z_0-a),\qquad bv=z_0-a,\qquad t^{dm+d}v\in C_\bullet .
\]
Subtracting $d_uv$ sets the constant term to $a$ and changes only the
next coefficient, by $-Bv$. This gives the required jet estimate.

Choose a full cycle representing $s_K([a])$. Its jet and the corrected
jet differ by a boundary, since the generic comparison is an equivalence
on the graded pieces of the finite $u$-filtration. Lift a primitive to a
polynomial of degree less than $m$ and subtract its full differential.
The resulting cycle realizes the corrected jet in the prescribed class.
\end{proof}

\begin{lemma}[Chain splitting and inverse]\label{lem:inverse}
There is a chain isomorphism $S\colon (C_{\bullet,K}[[u]],b)\to(C_{\bullet,K}[[u]],d_u)$ inducing $s_K$ on
constant homology classes. Write $S=\sum_{q\ge0}u^q S_q$, $S^{-1}=\sum_{q\ge0}u^q R_q$, and
$A_m=d(m+1)$. Then $S_0=R_0=\id$ and
\begin{equation}\label{eq:sbound}
             \rho(S_q)\le A_m,\qquad \rho(R_q)\le q A_m
                          \quad(1\le q<m).
\end{equation}
\end{lemma}
\begin{proof}
In the decomposition of Lemma~\ref{lem:contraction}, map each basis cycle
$a\in\im(\pi)$ to $w(a)$, each $y\in Y_K$ to itself and $by\in T_K$ to
$by+uBy$. Extend continuously by $K[[u]]$-linearity. Then $d_uS=Sb$
on each summand. On $T_K$ the only positive coefficient is $Bh$, with
bound $d$. Lemma~\ref{lem:jet-lift} bounds the coefficients on $\im(\pi)$.
Since the three projections are integral, this proves the estimate for $S$.
As $S_0=\id$, the coefficient of $u^q$ in
$S^{-1}=\sum_{r\ge0}(\id-S)^r$ is a signed sum of products of at most
$q$ factors $S_i$ with $1\le i\le q$. This proves~\eqref{eq:sbound}.
\end{proof}

For fixed stable $(g,n)$ with $n\ge1$ and fixed descendant orders,
choose the universal vertices of the finitely many types in~\eqref{eq:cei}.
Each is a finite chain of marked ribbon graphs
\cite[\S6.1 and Theorem~9.1]{CT}. As explained after~\eqref{eq:rho-dgla},
a single $N$ therefore bounds all input and output markings and the
descendant orders, independently of the model and ramification degree.
Set $m=2N+2$. In the following estimates we understand the Calabi--Yau shift.

\begin{lemma}[Directed and undirected edges]\label{lem:propagators}
For $0\le i,j\le N$, the $(i,j)$-coefficients of $F$, $H$, $H^{\mathrm{sym}}$ and
$D_H=H-H^{\mathrm{sym}}$ have pole bound $(i+j+1)A_m$. The directed sewing $\Theta$ has
bound zero.
\end{lemma}
\begin{proof}
With $\mu$ the chain Mukai pairing, the component formulas of
\cite[(2.39)--(2.40)]{ST} are
\[
 F_{ij}x=-\sum_{a=0}^j S_aR_{i+j+1-a}x,\qquad
 H_{ij}(x,y)=(-1)^j\sum_{a=0}^j \mu(S_aR_{i+j+1-a}x,y).
\]
The largest coefficient index is $i+j+1\le2N+1<m$. The two indices in each product
sum to $i+j+1$, so \eqref{eq:sbound} gives the stated bound. The pairing is integral
by Lemma~\ref{lem:open}, graded transposition preserves the bound, and $2$ is a unit
in $R$. Finally $\Theta$ applies $B$ to the constant coefficient.
\end{proof}

\begin{lemma}[A primitive with controlled denominators]\label{lem:delta}
\leavevmode\newline
On $C_{\bullet,-}=C_{\bullet,K}((u))/uC_{\bullet,K}[[u]]$, with differential $d_-=b+uB$, one may choose the antisymmetric
edge homotopy $\delta$ so that
\begin{equation}\label{eq:deltabound}
 [d_-,\delta]=D_H,\qquad
 \rho(\delta_{ij})\le(i+j+1)A_m+d\quad(0\le i,j\le N).
\end{equation}
\end{lemma}
\begin{proof}
Let $S_-$ be the automorphism on the quotient induced by the power series $S$ and extend
$h$ and $\pi$ coefficientwise. Conjugation gives a contraction for $d_-$,
\[
 \widetilde h=S_-h S_-^{-1},\qquad \widetilde\pi=S_-\pi S_-^{-1},\qquad
 d_-\widetilde h+\widetilde h d_-=\id-\widetilde\pi.
\]
These maps can only decrease the marking. For $p\le i\le N$, the component of $\widetilde h$ from $i$
to $p$ is $\sum_{a+b=i-p}S_a h R_b$. Its pole bound is $(i-p)A_m+d$. The corresponding bound
for $\widetilde\pi$ is $(i-p)A_m$.

The tensor-product differential $\partial$ on $C_{\bullet,-}^{\otimes2}$
admits the contraction
\[
 k=\widetilde h\otimes1+\widetilde\pi\otimes\widetilde h,\qquad
 \partial k+k\partial=1-\widetilde\pi\otimes\widetilde\pi .
\]
By homological symplecticity of $S$, the form $D_H$ is closed and induces
zero on homology \cite[Lemma~7.7]{CT}. Since $\widetilde\pi$ takes values
in cycles, $D_H(\widetilde\pi\otimes\widetilde\pi)=0$. The odd scalar
form $D_H k$ therefore has differential $D_H$. Antisymmetrizing it
gives $\delta$. For a term passing from $(i,j)$ through $(p,q)$, the
bounds for $k$ and $D_H$ (Lemma~\ref{lem:propagators}) add to
\[
 \big((i-p)+(j-q)\big)A_m+d+(p+q+1)A_m=(i+j+1)A_m+d .
\]
This proves \eqref{eq:deltabound}. The primitive exists on all output
modes since each output has only finitely many nonpositive powers of $u$.
\end{proof}

\begin{lemma}[Uniform graph bound]\label{lem:graph-pole}
With $m=2N+2$, put
\[
 M=nd+nNA_m+(3g-3+n)\big((2N+1)A_m+d\big).
\]
For insertions in $G_\bullet$ with the specified descendants, every scalar term in the graph
formula lies in $t^{-M}R$.
\end{lemma}
\begin{proof}
Represent each external class by an ordinary cycle of pole bound $d$
using Lemma~\ref{lem:contraction}. On the input $S$ raises the exponent
by at most $N$ in the modes tested by the vertex. On each output
$S_-^{-1}$ lowers the marking by at most $N$. Each leg operator therefore
contributes at most $NA_m$ to the pole bound. The chain pairing used to
evaluate the outputs and the categorical vertices are integral by
Lemma~\ref{lem:open}. Lemmas~\ref{lem:propagators} and~\ref{lem:delta}
bound the contribution of each internal edge by $(2N+1)A_m+d$.

Stability and $b_1\le g$ give
\[
 |V|\le\sum_v\bigl(2g(v)-2+\operatorname{val}(v)\bigr)=2g-2+n,
 \qquad |E|=b_1+|V|-1\le3g-3+n .
\]
Summing the leg and edge bounds gives $M$. Rational weights and
symmetry factors preserve this bound.
\end{proof}

\begin{lemma}[Smooth specialization]\label{lem:smooth-specialization}
Consider a smooth projective family of geometrically connected
Calabi--Yau varieties of dimension $d>0$ on a punctured disc.
Suppose the family, volume form, homogeneous symplectic splitting
and insertions are defined over $M_0=\operatorname{Frac}\C\{t\}$,
using filtered de Rham cohomology for the linear data. For fixed stable $(g,n)$
with $n\ge1$ and fixed descendant orders, the correlator over $M_0$
has Laurent expansion equal to the correlator over $\C((t))$.
After shrinking the disc it is holomorphic away from zero, with
value the fiberwise correlator at every smooth point $a\ne0$.
Its Taylor series there is computed by the family over $\C[[t-a]]$.
\end{lemma}

\begin{proof}
First extend scalars on a smooth projective fiber. The generating
bundle and finite affine cover of Lemma~\ref{lem:open} pull back
under any field extension. The cyclic model and its operations on
Hochschild chains extend one tensor length at a time.

To extend the splitting, consider the exact sequence of jets
\[
 0\longrightarrow (u^m C_\bullet,b)\longrightarrow J_{m+1}C_\bullet
 \longrightarrow J_m C_\bullet\longrightarrow 0 .
\]
For $i-1+2m>d$, the kernel has zero homology in degrees $i$ and
$i-1$ by smooth HKR. Thus homology stabilizes in each degree.
Surjectivity on chains then identifies the degree-$i$ homology of
the inverse limit with that of a sufficiently long jet. Hence the
splitting extends by scalars. Extending $S$, $S^{-1}$ and the edge
homotopy coefficientwise suffices for the correlator by the marking
bound and finiteness of the graph sum.

Now work over $A=\C[[z]]$ at a smooth point where the data extend
and the volume form is a generator. The Hodge groups are free and
commute with base change, and the Hodge spectral sequence degenerates
\cite[opening of \S7]{IKN}. Thus Lemma~\ref{lem:open} applies.
Smooth relative HKR and the comparison of mixed complexes
\cite[Theorem~4.7]{ChenTu} identify Hochschild and negative cyclic
homology with the Hodge and filtered de Rham modules, compatibly
with reduction.

Indeed, on a finite affine \v Cech cover, restriction and the
inclusions $\{\OO_U\}\subset\Perf(U)$ in the trace comparison
\cite[diagram~(1)]{ChenTu} commute with reduction. The affine bar
terms and the chains of our cyclic model are $A$-flat, so ordinary
reduction computes derived reduction. For negative cyclic homology
use the finite jets above and the comparison in Lemma~\ref{lem:jet-lift}.
The Todd factor and its inverse are defined over $A$.

The contraction of Lemma~\ref{lem:contraction} is integral since
$T=\im b$ in its proof. For each basis cycle $a_0\in\im(\pi)$, let
$w$ represent the split lift of $[a_0]$ in negative cyclic homology
over $A$. Since $w_0-a_0$ is a boundary, we can take
\[
 w'=w-(b+uB)h(w_0-a_0),\qquad w'_0=a_0 .
\]
Lemma~\ref{lem:inverse} now gives $S$ and $S^{-1}$ over $A$ in
every order. In Lemma~\ref{lem:delta} the identity
$D_H(\widetilde\pi\otimes\widetilde\pi)=0$ holds over the fraction
field and hence over $A$, so that construction gives an integral
edge homotopy as well. The resulting graph sum computes the generic
scalar and reduces to the graph sum for the closed fiber with its
given splitting.

Finally, spread out the projective equations, volume trivialization,
bases adapted to the Hodge filtration, splitting matrices and insertions
over a finitely generated $\C$-subalgebra $B\subset M_0$. After inverting
finitely many elements in $B$, we have a smooth projective model
satisfying the required identities. The generators of $B$ and these
inverses are holomorphic on a common punctured disc.
For $a\ne0$ there, Taylor expansion gives
\[
       B\longrightarrow\C[[t-a]],\qquad
       \operatorname{Frac}B\hookrightarrow\C((t-a)).
\]
Injectivity follows from the identity theorem. Apply the two
comparisons above to the correlator over $\operatorname{Frac}B$,
first at $a$ and then by scalar extension to $M_0$ and $\C((t))$.
\end{proof}

\Needspace{9\baselineskip}
\subsection{The semistable extension theorem}\label{sec:proof}

\begin{runinresult}{Theorem}{Semistable extension}\label{th:main-semistable}
Let $X_K$ be a smooth projective geometrically connected Calabi--Yau
variety of dimension $d>0$ over $K=\C((t))$. Let $K'/K$ be a finite
extension with valuation ring $R'$. Suppose that $X_{K'}=X_K\times_K K'$
admits a projective strictly semistable model $X/R'$ on which the
volume form $\Omega$ generates $\omega_{X/R'}$ and the homogeneous
symplectic splitting $s$ extends in the sense of Definition~\ref{def:split}.
Let $g\ge0$, $n\ge1$ and $2g-2+n>0$. For all $k_i\ge0$ and all
primary insertions $\alpha_i$ in the graded Hodge lattice $G_\bullet$
of this model, we have
\[
 \big\langle\alpha_1\psi^{k_1},\ldots,\alpha_n\psi^{k_n}
 \big\rangle^{\Omega,s}_{g,n}\in R'.
\]
If the data are defined over $K$, the correlator belongs to $R=\C[[t]]$.
For a projective family and data over the convergent local ring
$\C\{t\}$, the corresponding correlator is holomorphic at the origin.
\end{runinresult}

\begin{proof}
After the preliminary finite extension, write $R$, $K$ and $t$ for
the valuation ring, its fraction field and a uniformizer, respectively.
Put $S=\operatorname{Spec}R$. For $e\ge1$ make the base
change $S_e=\operatorname{Spec}R_e\to S$ with $R_e=\C[[\tau]]$ and
$t=\tau^e$. Write $X_e$ for
the semistable modification in the diagram
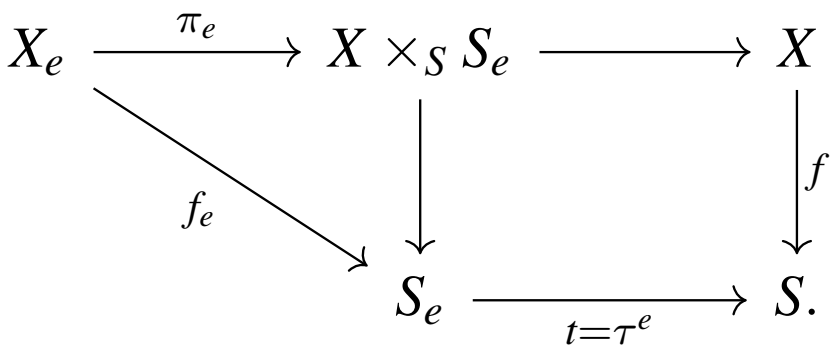
\[
\begin{tikzcd}[column sep=large,row sep=large]
 X_e \arrow[r,"{\pi_e}"] \arrow[dr,swap,"{f_e}"]
   & X\times_S S_e \arrow[r] \arrow[d] & X \arrow[d,"f"] \\
   & S_e \arrow[r,"{t=\tau^e}"'] & S .
\end{tikzcd}
\]
The right square is Cartesian. Order the components of $D$. After
base change the chart \eqref{eq:semistable-chart} has equation
$x_1\cdots x_r=\tau^e$. The canonical unimodular triangulation of
the height-one slice $e\Delta^{r-1}$ is projective and compatible
with restriction to faces \cite[Theorem~3.5]{ALT}. The subdivisions
therefore glue to $\pi_e$, an isomorphism on the generic fiber.
Regularity of the cones and height one of the rays give strict
semistability of $f_e$.

The relative log cotangent bundle pulls back along the composite
$X_e\to X$, since its toroidal generators are character differentials
modulo the base differential and $e$ is invertible. Thus the pulled-back
volume still generates the determinant.

Since $R_e$ is finite free over $R$, flat base change and pullback give
\[
 P_{p,q}\colon H^q(X,\Omega^{p,\log}_{X/S})\otimes_R R_e
 \longrightarrow H^q(X_e,\Omega^{p,\log}_{X_e/S_e}).
\]
On both models the top logarithmic forms give the relative dualizing
sheaf and the Hodge groups are free. By relative Serre duality,
wedge product followed by trace pairs bidegrees $(p,q)$ and $(d-p,d-q)$
perfectly. Since $\pi_e$ is an isomorphism on the generic fiber, pullback
preserves the pairings over $\operatorname{Frac}R_e$ and hence over
$R_e$. In dual bases the square matrices satisfy
$P_{p,q}^{\,t}P_{d-p,d-q}=1$, so each is invertible.

By $E_1$-degeneration these are the graded maps of the filtered
pullback on log de Rham cohomology. The filtration is finite, so
pullback identifies the filtered lattices after scalar extension.
In particular the splitting and insertions still extend.

Write $c(t)$ for the chosen scalar. Base change gives $c(\tau^e)$ on
the generic fiber. Morita invariance with the specified volume and
splitting preserves this scalar across $\pi_e$ and under a change of
cyclic model \cite[Theorem~5.12]{AT}. The universal vertices and
descendant orders are independent of $e$, so Lemma~\ref{lem:graph-pole}
gives the same pole bound $M$ for every $e$. Thus if $c\ne0$,
\begin{equation}\label{eq:descent}
              e\,\ord_t c=\ord_\tau c(\tau^e)\ge-M
                    \qquad\text{for every }e\ge1 .
\end{equation}
It follows that $\ord_t c\ge0$. The same valuation identity descends regularity across the
preliminary finite cover for data defined downstairs. The extended multilinear form on
$G_\bullet$ may in particular be reduced modulo $t$.

For a projective family and data over $\C\{t\}$,
Lemma~\ref{lem:smooth-specialization} identifies the fiberwise correlator with a germ
in $\operatorname{Frac}(\C\{t\})$ whose Laurent series is the formal
correlator above. Since
\[
 \operatorname{Frac}(\C\{t\})\cap\C[[t]]=\C\{t\}
 \quad\text{in }\C((t)),
\]
the correlator is holomorphic at the origin.
\end{proof}

Since $[\Omega]$ lies in $\Gr_F^d\mathcal H^d$, the dilaton equation
also gives regularity of the vacuum $F_g$ for every $g\ge2$.

\begin{corollary}\label{cor:cei-elliptic}
  The CEI of the universal family of elliptic curves, computed with
  respect to the complex-conjugate splitting, belong to the ring of quasi-holomorphic,
  modular forms.  Each individual potential
\[
  \big\langle \alpha_1\psi^{k_1},\ldots,\alpha_n\psi^{k_n}
       \big\rangle_{g,n}
\]
  is uniquely determined by its value at finitely many
  points in the moduli space of elliptic curves. 
\end{corollary}

\begin{proof}
  The correct behavior with respect to the $\operatorname{SL}_2(\Z)$ action
  follows from the calculations in~\cite{CT2}.  The only missing
  aspect of the argument was the finite limit of the CEI at the cusp
  which is established by the theorem above.  The final statement
  follows from the fact that each individual CEI potential has a
  specific weight (determined by the weights of the arguments), and
  the vector space of quasi-holomorphic, modular forms of a given
  weight is finite-dimensional.  
\end{proof}

This corollary is the mirror symmetric analogue of the result of~\cite{OP} that
Gromov-Witten potentials of elliptic curves yield quasi-modular forms.

\section{Nodal degenerations of threefolds}\label{sec:nodal}

We prove extension on the original smoothing in Section~\ref{subsec:sink}.
In Section~\ref{subsec:small-resolution} we identify the value at the
node by comparison with a small resolution.

\subsection{Geometry of a transverse node}\label{sec:geometric-input}

We work over $S=\operatorname{Spec}R$, with $R=\C[[t]]$ and $K=\C((t))$.
Let $f\colon X\to S$ be the base change of a projective smoothing over
$\C\{t\}$ of a threefold $X_0$ whose only singularity is an ordinary
double point. Assume that $X_K$ is a strict Calabi--Yau threefold.
We use the convergent family to define monodromy and specialization.
The volume form and the insertions may have formal coefficients.

We assume the smoothing is transverse, so in a local equation
$q(x)+tG(x,t)=0$ with $q$ nondegenerate we have $G(0,0)\ne0$.
The total space is regular, and the Morse lemma gives coordinates
in which
\[
                q(x)=x_1^2+x_2^2+x_3^2+x_4^2=t .
\]

Let $(\mathcal H^j,F^\bullet)$ be the completed stalk at $t=0$ of
Deligne's canonical extension of the degree-$j$ de Rham bundle with
its extended Hodge filtration. We likewise complete the canonical
extensions of flat subbundles.
Write $H=\mathcal H^3$ and $H_0=H/tH$ for its limiting fiber.
In $F^p_0$ and $U_{p,0}$ the last subscript likewise denotes the
fiber at $t=0$. We reserve $C_0$ for the degree-zero term of the
chain complex $C$. Let $T$ denote monodromy around $t=0$.
The Todd twist acts trivially on
$H^3_{\mathrm{dR}}(X_K/K)$ because $c_1(T_{X_K/K})=0$ and its
remaining positive-degree terms have degree at least four.

For the vanishing sphere $\delta$ with
Poincar\'e dual $a_\delta$, Picard--Lefschetz gives, up to sign, the formula \cite{SGA7II}
\[
              Nx=\Bigl(\int_\delta x\Bigr)a_\delta,
              \qquad N=\log T,\quad N^2=0.
\]
We write $\ker N$ for the invariant subspace of $H_0$ and, over
$R$, for the span in $H$ of the invariant flat sections. Since
$\delta$ is monodromy invariant, integration over $\delta$ extends
across the origin and induces an $R$-linear map $H\to R$.

The central hypersurface $X_0$ is Cohen--Macaulay and regular in
codimension one, hence normal. It is connected by Stein
factorization. Indeed, $f_*\mathcal O_X$ is finite over $R$, embeds in
$K$ by flatness and generic connectedness, and equals $R$ by integral
closedness \cite[Tag~03H0]{StacksStein}. Normality and connectedness now give
integrality. A volume form on $X_K$ has divisor $mX_0$ when viewed as
a rational section of the relative dualizing line. Since
$\operatorname{div}(t)=X_0$, division by $t^m$ gives a generator of
$\omega_{X/S}$.

To identify the resulting lattice with $F^3H$, put
$R'=\mathbb C[[\tau]]$, $t=\tau^2$, and blow up the singular point of
$X'=X\times_S\operatorname{Spec}R'$. Write
$\rho\colon Y\to X'$ for the blowup and
$E$ for its exceptional divisor. Locally $X'$ has equation $q(x)=\tau^2$.
In a chart $x_1=r$, $x_i=r y_i$, $\tau=rv$, the strict transform has
equation $q(1,y)=v^2$ and the special fiber is $rv=0$. The remaining
charts give the same normal-crossings description or have just the
exceptional component. Adjunction on the blowup of the smooth
five-dimensional ambient space gives
\[
         \omega_{Y/R'}=\rho^*\omega_{X'/R'}(2E).
\]
The discrepancy is $4-2=2$. Since $X'$ is normal and $E$ maps to a
point, $\rho_*\mathcal O_Y(2E)=\mathcal O_{X'}$. On this semistable
model the relative logarithmic top forms are $\omega_{Y/R'}$.
Steenbrink's comparison therefore identifies the top Hodge lattice
with the pushforward of $\omega_{X'/R'}$ \cite{Steenbrink}. Unipotent
monodromy makes the canonical extension compatible with the base
change. Faithful flatness gives the claimed identification over $R$.

For a convergent generator $\Omega$ of $F^3H$, the Morse chart
expresses $\Omega$ as a unit times the residue of
$dx_1\wedge\cdots\wedge dx_4/(q-t)$. The substitution
$x_i=\sqrt{t}\,z_i$ on the vanishing sphere gives
\begin{equation}\label{eq:nodal-vanishing-period}
                     \int_\delta\Omega=t\,c(t),\qquad c(0)\ne0 .
\end{equation}
Indeed the numerator contributes $t^2$ and the denominator contributes
$t$. The residue of the constant term restricts to a nonzero
multiple of the volume form on the real unit sphere. Odd terms integrate
to zero. Any other $R$-generator differs by a unit in $R$, so
\eqref{eq:nodal-vanishing-period} holds for every such generator.
In particular $a_\delta\ne0$ globally and
$\ker N=(\mathbb C a_\delta)^\perp$. Under the ramified substitution $t=z^m$ the period has order $m$, which explains the transversality assumption in the gap statement.

We compute the negative Hochschild groups before the Calabi--Yau
shift, with $|b|=-1$, $|B|=1$ and $|u|=-2$. The weight-$p$ summand
of the Hochschild complex is $(\bigwedge^p\mathbb L_{X/S})[p]$
\cite[Theorem~3.1.3]{BF}. At the node, with local ring $A$, the
cotangent complex is $[A\xrightarrow{1\mapsto dq} A^4]$ in
cohomological degrees $-1,0$. In characteristic zero its graded
exterior power computes the derived exterior power. Before the
shift $[p]$ this gives the Koszul complex
\[
 K_p^{j-p}=\bigwedge^j A^4\quad(0\le j\le r),\qquad
 d_{K_p}^{j-p}=dq\wedge(-)\quad(0\le j<r),\qquad r=\min(p,4).
\]
All other terms and differentials vanish. Since the entries of $dq$
form a regular sequence, the only nonzero cohomology groups are
\[
 H^0(K_p)=(\Omega^p_{X/S})_{\rm node}\quad(0\le p\le3),\qquad
 H^{4-p}(K_p)=A/(2x_1,\ldots,2x_4)\quad(p\ge4).
\]
In the second case the residue field occurs in Hochschild degree
$2p-4$ after the shift.

A threefold node is a $1$-Du Bois local complete intersection.
By the base-change theorem of Friedman and Laza,
$H^j(X,\Omega^p_{X/S})$ is free and commutes with base change for
$p=0,1$ and all $j$ \cite[Theorem~1.2 and Example~3.7]{FL}.
Apply their result over $R/(t^a)$ and pass to the inverse limit by
formal functions. In particular
Lemma~\ref{lem:open} gives a finite free cyclic model $\mathcal A$ for the
chosen volume. Its reduced Hochschild mixed complex is quasi-isomorphic
to the ordinary relative Hochschild chains of $X/S$ \cite[Theorem~4.7]{ChenTu}.

The only group of negative Hochschild degree outside these two
columns is $H^3(X,\Omega^2_{X/S})$. On the normal Gorenstein
threefold $X_0$, exterior multiplication identifies
$\mathcal Hom(\Omega^2_{X_0},\omega_{X_0})$ with $\Omega^1_{X_0}$.
Indeed, the identification holds on the smooth locus and both
sheaves are reflexive. The dual is reflexive on a normal variety,
and the conormal presentation gives $\Omega^1_{X_0}$ depth two at
the node. Serre duality on $X_0$ thus gives
\[
 H^3(X_0,\Omega^2_{X_0})^\vee=H^0(X_0,\Omega^1_{X_0})=0,
\]
by the $p=1$ base-change result and $h^{1,0}(X_K)=0$.
Top cohomology is right exact in relative dimension three, so the
vanishing lifts to $H^3(X,\Omega^2_{X/S})$ by Nakayama.
The strict Calabi--Yau vanishings in the first two columns now leave
precisely the free negative groups
\begin{equation}\label{eq:nodal-negative-hh}
 \HH_{-3}(X/S)=H^3(X,\mathcal O_X),\qquad
 \HH_{-1}(X/S)=H^2(X,\Omega^1_{X/S}).
\end{equation}

\begin{proposition}[Lifting invariant classes]\label{prop:ordinary-invariant-lift}
For $0\le p\le2$, every section $\alpha$ of $F^pH\cap\ker N$ over $R$
has a representative in the ordinary relative negative cyclic complex
of $X/S$, in the middle de Rham component of total degree $2p-3$.
It can be chosen so that its reduction at $t=0$ has periodic class
$\mathrm{sp}^{-1}(\alpha(0))\in H^3(X_0,\C)$, where $\mathrm{sp}$ is
specialization to the limiting cohomology.
\end{proposition}

\begin{proof}
The vanishing-cycle sequence \cite[\S4.2, (4.1)]{FLLiminal} and
Picard--Lefschetz identify $H^3(X_0,\C)$ with $\ker N\subset H_0$
via $\mathrm{sp}$, since the Milnor fiber is homotopy equivalent to
$S^3$ and $a_\delta\ne0$.

Put $\mathcal D=\mathbf R\Gamma(X,\widehat{\mathrm{dR}}_{X/R})$.
By the rational Hodge decomposition \cite[Proposition~2.4 and \S2.2]{Pridham},
the map from negative to periodic cyclic homology in weight $p$ and
degree $2p-3$ is $H^3(F^p\mathcal D)\to H^3(\mathcal D)$
(see \cite[Theorem~1.1]{Ant} for the associated graded).
For $A_a=R/(t^a)$, Pridham's comparison \cite[Lemma~2.12]{Pridham}
on $X\times_S\operatorname{Spec}A_a$ gives, on passing to the limit,
\[
 H^3(\mathcal D)\cong H^3(X_0,\C)\otimes_\C R .
\]
Indeed, the finite Hodge quotients are perfect and commute with base
change by properness and the flat local complete intersection hypothesis.
Thus they are $t$-adically complete, and the two derived inverse
limits commute. The comparison here is unfiltered.

Pullback to the semistable model $Y$ followed by passage to logarithmic
forms gives the following diagram with exact rows, where $H'=H\otimes_R R'$.
\begin{equation}\label{diag:nodal-filtration}
\begin{tikzcd}[column sep=large,row sep=small]
 H^3(F^p\mathcal D) \arrow[r]\arrow[d] &
 H^3(\mathcal D) \arrow[r]\arrow[d] &
 H^3(\mathcal D/F^p) \arrow[d,hook]\\
 F^pH' \arrow[r,hook] & H' \arrow[r,two heads] & H'/F^pH'.
\end{tikzcd}
\end{equation}
The middle arrow sends $z\otimes1$ to the invariant flat section with
value $\mathrm{sp}(z)$ at zero. Indeed, extend $z$ to the analytic total
space over a small disc \cite[\S5]{KSS}. Its pullback to $Y$ gives this
section by semistable comparison \cite{Steenbrink}. By proper GAGA and
the construction in \cite[Lemma~2.12]{Pridham}, both classes modulo
$\tau^{2a}$ are the image of $(\rho|_{Y_0})^*z$ under the inclusion
of constants into relative log forms. Hence they agree over $R'$.

The right vertical arrow is injective after inverting $t$ by smooth
comparison on the finite Hodge quotient. Its source is torsion-free.
Indeed, for $p\le2$ the cotangent calculation above identifies
$\mathcal D/F^p$ with $\mathbf R\Gamma(X,\Omega^{<p}_{X/S})$.
Since $H^2(X,\OO_X)=H^3(X,\Omega^1_{X/S})=0$, the graded pieces
in degree three are $H^{3-j}(X,\Omega^j_{X/S})$ for $0\le j<p$,
which are free by \cite[Theorem~1.2]{FL}.

Now $x=(\mathrm{sp}^{-1}\otimes1)(\alpha)$ maps to $\alpha\otimes1$
in $F^pH'$. By \eqref{diag:nodal-filtration} its image in
$H^3(\mathcal D/F^p)$ vanishes, so $x$ lifts to $H^3(F^p\mathcal D)$.
Choose a cycle representing this lift in the negative cyclic complex.
For $a=1$ the comparison
is the usual de Rham--Betti comparison
\cite[Corollary~4.27]{Bhatt}, \cite[IV, Theorem~1.1]{Hartshorne},
so the periodic class of its reduction is $\mathrm{sp}^{-1}(\alpha(0))$.
\end{proof}

Choose a monodromy-stable flat symplectic opposite flag
$U_0\subset U_1\subset U_2$ in middle degree. On the central fiber of
the canonical extension we require
\[
 F^{p+1}_0\oplus U_{p,0}=H_0\quad(0\le p\le2),\qquad
 U_{1,0}=U_{1,0}^\perp,\qquad U_{2,0}=U_{0,0}^\perp .
\]
With $U_3=H$, the splitting $s$ inverts the projection
$F^pH\cap U_p\to\Gr_F^pH$. In all other degrees we use the diagonal
Hodge splitting. Stability and isotropy give $U_1\subset\ker N$.
Indeed, if $x\in U_1$ and $Nx\ne0$, then $Nx\in U_1$ pairs
nontrivially with $x$ by Picard--Lefschetz. Thus the prescribed lifts
of both negative Hochschild groups are invariant.

Such flags exist. Put $V=\operatorname{im}N$ in $H_0$. The bottom
step $W_2=V$ in the monodromy weight filtration is a rational line of
type $(1,1)$, so $V\cap F^2_0=0$. Pairing with $V$ cuts out a hyperplane in the Lagrangian $F^2_0$.
It maps injectively to $V^\perp/V$ with Lagrangian image, since
the image is isotropic of half the dimension of the quotient. Let $L$ be a complementary
Lagrangian in the quotient. Set
\[
 U_{1,0}=\{x\in V^\perp:x\bmod V\in L\},\qquad
 U_{0,0}=\C z,\qquad U_{2,0}=U_{0,0}^\perp,
\]
where $z\in U_{1,0}$ pairs nontrivially with $\Omega(0)$.
Such a $z$ exists since $U_{1,0}$ is Lagrangian and transverse to $F^2_0$.
Monodromy stability gives flat subbundles whose canonical extensions
remain opposite after shrinking the disc. Choosing
$U_{0,0}=V$ gives an opposite only on the punctured disc. The lift
of a generator of $\Gr_F^0 H$ then has a pole, being proportional
to $a_\delta/\int_\delta\Omega$.

Pullback from ordinary to logarithmic forms over $R'$ and descent give
\[
 \HH_{2p-3}(X/S)\longrightarrow\Gr_F^pH,\qquad p=0,1.
\]
Apply Proposition~\ref{prop:ordinary-invariant-lift} to the split lifts
of an $R$-basis of the target. The resulting cycles reduce modulo $u$
to classes mapping onto this basis. Thus the map is surjective.
It is an isomorphism because the source is free by
\eqref{eq:nodal-negative-hh} and the ranks agree by generic-fiber HKR.

\Needspace{12\baselineskip}
\begin{definition}[Invariant insertions]\label{def:invariant-insertion}
Let $I=\sum_{k\ge0}\alpha_k\psi^k$ be a formal series with coefficients
in the primary lattice
$G_\bullet$ of the Deligne extension, where
$G_i=\bigoplus_{p-q=i}\Gr_F^p\mathcal H^{p+q}$.
For $\alpha_k\in G_i$ the split lift $(-u)^ks(\alpha_k)$ has total
degree $i-2k$. We call $I$ \emph{invariant} if the sum of its split
lifts lies in the $R$-span of the monodromy-invariant flat sections
in each de Rham degree and total degree.
Only de Rham degree three imposes a condition. Denoting the component
of de Rham degree three and total degree $m$ by $[\,\cdot\,]_{3,m}$,
we require
\[
 \int_\delta\left[\sum_k(-u)^k s(\alpha_k)\right]_{3,m}=0
 \qquad\text{for every }m .
\]
Each such sum is finite since $i\le3$. Evaluation at $n$ markings
also uses only finitely many terms. Indeed, the dimension formula
$\sum_j(i_j-2k_j)=n$ forces $\sum_j k_j\le n$.
\end{definition}

For example, in the period-one frame of
Section~\ref{subsec:conifold-gap}, put $t_c=\int_\delta\Omega$.
The two terms of $[\nabla_{t_c\partial_{t_c}}\Omega]+[\Omega]\psi$
both have total degree one. Their split periods are $t_c$ and $-t_c$,
so their sum is invariant although neither term is invariant alone.

\subsection{The modified mixed complex and the annulus operations}\label{sec:paired}

Write $C=C_\bullet(\mathcal A/R)$ for the reduced Hochschild complex
of the cyclic model in Section~\ref{sec:geometric-input}. We will
split off $E=H_{<0}(C,b)$ as a summand with $b=B=0$ and transport
the pairing and the string vertex to the resulting model.

A mixed complex is a dg module over
\[
 \Lambda=R[\epsilon]/(\epsilon^2),\qquad
 |\epsilon|=1,\quad d\epsilon=0,\quad \epsilon x=Bx .
\]
We use the unshifted grading, so $|b|=-1$.
The good truncation
$\tau_{\ge0}C$ has term $\ker(b\colon C_0\to C_{-1})$ in degree
zero, agrees with $C$ in larger degrees, and is stable under $B$.
Take a connective semifree mixed resolution
$D\to\tau_{\ge0}C$. Start with free $\Lambda$-generators mapping to
cycles that generate homology. At each stage kill generators $[z]$
of the kernel on homology by adjoining $y$ with $by=z$ and mapping
$y$ to a primitive of the image of $z$. Since $|y|=|z|+1>0$, the
resolution stays connective. Every cycle occurs at a finite stage.

For each basis element $e\in E$ choose the integral negative cyclic
lift $\xi_e=\sum_{j\ge0}u^je_j$ from Section~\ref{sec:geometric-input}.
Resolve $Re$ by free $\Lambda$-generators $x_j$ of degree $|e|+2j$.
The map $x_j\mapsto e_j$ to $C$ is a mixed map since
\[
 \begin{array}{lll}
 bx_0=0, & bx_{j+1}=-\epsilon x_j, & j\ge0,\\
 be_0=0, & be_{j+1}=-B e_j, & j\ge0 .
 \end{array}
\]
The augmentation sends $x_0$ to $e$ and the other generators to zero.
Summing over the basis gives a semifree resolution $P\to E$ and
strict mixed quasi-isomorphisms
\begin{equation}\label{eq:nodal-roof}
     C\longleftarrow D\oplus P\longrightarrow Q=D\oplus E .
\end{equation}
They remain quasi-isomorphisms on finite $u$-jets by induction on
the jet order and on negative cyclic completions by derived inverse
limit. The cycle $\sum_j u^jx_j$ is sent to $\xi_e$ and $e$,
respectively. Thus the prescribed splitting is constant on $E_K$ in
the model $Q$.

\smallskip
\noindent\emph{The pairing.}
Write $\overline M$ for $M$ with circle operator $-B$.
We form the resolutions in unshifted degrees, but impose symmetry
and adjointness on $M[3]$. The annulus $\mu$ has degree $-6$ there.
For $\sigma=\sigma_3$, its transport to $M\otimes\overline M$ is
\[
 \nu(x,y)=(\mu\circ(\sigma\otimes\sigma))(x,y)
          =(-1)^{|x|}\mu(\sigma x,\sigma y).
\]
It is a degree-zero mixed map, since
$\nu(bx,y)=-(-1)^{|x|}\nu(x,by)$ and
$\nu(Bx,y)=(-1)^{|x|}\nu(x,By)$. Transporting the graded transpose
on $M[3]$ gives
\[
                 \nu^{\rm tr}(x,y)=-(-1)^{|x||y|}\nu(y,x).
\]
In particular the sign is positive in degrees $3$ and $-3$.
We use this same transpose on transported homotopies.

On $Q=D\oplus E$ we take
\[
 \nu_Q=\begin{pmatrix}
 \nu_{DD} & \nu_{DE}\\
 \nu_{DE}^{\rm tr} & 0
 \end{pmatrix}.
\]
To compare the forms from $C$ and $Q$ on $D\oplus P$, take
$\nu_{DD}$ to be the pullback from $C$ on $D\otimes\overline D$.

For the cross term the augmentation induces a quasi-isomorphism
\[
 \Hom_\Lambda(D\otimes\overline E,R)
 \longrightarrow \Hom_\Lambda(D\otimes\overline P,R).
\]
Indeed $D\otimes\overline E$ is a sum of shifts of $D$, since $B$
vanishes on $E$. Also, tensoring two semifree resolutions over $R$
with the diagonal circle action gives a semifree module. This follows
by filtering both factors and observing that $\Lambda\otimes_R\Lambda$
is free for the diagonal action, with basis $1\otimes1,1\otimes\epsilon$.
The augmentation thus compares semifree modules by a quasi-isomorphism.
Choose $\nu_{DE}$ representing the class of the form from $C$ under
this comparison, together with a mixed homotopy between the pullbacks.

For the last block, resolve each $R(e\otimes e')$ in
$E\otimes\overline E$ as in \eqref{eq:nodal-roof}. The comparison
with $P\otimes\overline P$ sends its $m$th generator to
\[
 z_m=\sum_{i+j=m}(-1)^j x_i\otimes x'_j .
\]
The sign from $\overline P$ gives $bz_{m+1}=-Bz_m$ for the diagonal
action. Since $z_0$ augments to $e\otimes e'$, summing these maps
gives a quasi-isomorphism between semifree resolutions.
Evaluation against the transported
form from $C$ gives
\[
 \sum_{i+j=m}(-1)^j\nu_C(e_i,e'_j)
 =(-1)^{m+|e|}[u^m]\langle\sigma\xi_e,\sigma\xi_{e'}\rangle_{\rm hres},
\]
since $|e_i|=|e|+2i$ and the higher residue sign is $(-1)^i$.
All coefficients vanish over $K$ by symplecticity and degree, hence
over $R$. The form on $P\otimes\overline P$ is therefore mixed
nullhomotopic. Combining the blocks and averaging with the indicated
transpose gives a
homotopy symmetric on the suspended complexes.

For use with the string vertex, replace each arrow of
\eqref{eq:nodal-roof} by its mixed mapping cylinder, paired by
pullback from its target. The endpoints are graded split isometric
inclusions and $b$-quasi-isomorphisms.

To join the two forms $\mu_0,\mu_1$ on $M[3]$ for $M=D\oplus P$,
let $J$ be the
cellular chains of the interval with $de=e_1-e_0$. Choose the symmetric
homotopy $h$ above with $d_{\Hom}h=\mu_1-\mu_0$. Write $\mu_J(a,b)$
for the form on $M[3]$ obtained by moving the interval factors $a,b$ to
the front with the Koszul sign. For $i,j\in\{0,1\}$ define the pairing
on $M[3]\otimes J$ by
\[
 \mu_J(e_i,e_j)=\tfrac12(\mu_i+\mu_j),\qquad
 \mu_J(e,e_i)=\mu_J(e_i,e)=\tfrac12 h,\qquad
 \mu_J(e,e)=0 .
\]
The restriction to $M[3]\otimes e_i$ is $\mu_i$. For the edge we have
$\mu_J(de,e_i)=d_{\Hom}(h/2)$, and the two terms in the
boundary of $e\otimes e$ cancel under the pairing. This gives a
zigzag of strict paired inclusions between $C$ and $Q$.

\smallskip
\noindent\emph{Transfer of the vertex.}
We explain why the zigzag transports the marked invariants. For a
paired mixed complex $M$ write $M_+=M[[u]]$, $M_-=M[u^{-1}]$, with
the quotient differential on $M_-$. In the operations of
\eqref{eq:hhat} we understand the Calabi--Yau shift and use the
subalgebra
\[
 \widehat{\mathfrak h}(M)=
 \prod_{w\ge1}\ \bigoplus_{\substack{g,\ell\ge0,\ k\ge1\\2g-2+k+\ell=w}}
 \hbar^g\lambda^w
 \Hom^c\!\left(\Sym^k(M_+[1]),\Sym^\ell M_-\right)[2].
\]
The shifts here indicate parity as in \eqref{eq:hhat}. In particular
the total marking bound may depend on $w$. A vertex means a
Maurer--Cartan element of this algebra. For a paired inclusion
$i\colon M\hookrightarrow M'$ let $\widehat{\mathfrak h}(i)$ consist
of pairs $(f,f')$ satisfying
\[
            i_-^{\odot\ell} f=f'i_+^{\odot k}
            \quad\text{in every component}.
\]
This is a dg Lie subalgebra of the product because $i$ preserves
$b,B$ and the annulus pairing.

\begin{lemma}[Transfer of vertex gauge classes]\label{lem:vertex-transfer}
Let $i$ be a graded split inclusion of paired mixed complexes with
degreewise free terms over $R$ or a field of characteristic zero.
If $i$ is a $b$-quasi-isomorphism, both projections from
$\widehat{\mathfrak h}(i)$ induce bijections on vertex gauge classes.
Over a field, for finite-dimensional perfectly paired homology and
a symplectic splitting of the Hodge filtration, this correspondence preserves
the marked CEI with the transported splitting.

Over a field the transfer also applies simultaneously to two such
zigzags related by paired inclusions, provided the horizontal maps and
pairing homotopies commute with the inclusions. A compatible pair
of vertices then has compatible representatives after transfer.
The vertical inclusions need not be injective on homology.
\end{lemma}

\begin{proof}
Fix a weight $w$. The differential preserves weight and the bracket
adds weights. At a fixed bound on total marking, filter successively
by genus, number of inputs and total marking, using lower bounds
on the first two and an upper bound on the third. These filtrations
are finite. Indeed $\hbar\Delta$ raises genus, $\iota$ raises
input number and $uB$ lowers total marking. Only $b$ remains on the
associated graded.

At fixed markings denote the inclusions of input and output powers
by $I\subset I'$ and $O\subset O'$. The first projection is surjective
and the second injective, with
\[
 \ker\mathrm{pr}_1=\Hom(I'/I,O'),\qquad
 \operatorname{coker}\mathrm{pr}_2=\Hom(I,O'/O).
\]
These identifications use the graded splittings. The quotient $M'/M$
is $b$-contractible since it is acyclic with free terms and free
boundaries over a DVR or a field. Thus $i$ is a chain homotopy
equivalence for $b$. The same holds on tensor powers and their
graded symmetric summands by averaging. Hence $I'/I$ and $O'/O$
are contractible by the same argument, so both Hom complexes contract.
The filtrations and the increasing union over marking bounds give
quasi-isomorphisms at weight $w$.

By exactness of products the projections are quasi-isomorphisms
on each step $F^p=\prod_{w\ge p}\widehat{\mathfrak h}_w$ of the
complete weight filtration. Over $R$ we restrict scalars to $\C$.
In both cases we reverse the integer grading to use cohomological
degrees and apply the filtered Goldman--Millson theorem
\cite[Theorem~2.2]{DR} to obtain the asserted bijections.

To transfer a gauge class from $M$ to $M'$, lift it through
$\mathrm{pr}_1$ and apply $\mathrm{pr}_2$. For the split zigzag above
this commutes with reduction, since compatibility survives reduction
and the lift is unique up to gauge.

\smallskip
\noindent\emph{Comparison with the Fock construction.}
Over a field take the same positive weights in the symmetric-output
algebras, with $k=0$. We have a commutative diagram
\begin{equation}\label{diag:nodal-vertex}
\begin{tikzcd}[column sep=large,row sep=small]
 \mathfrak h_{M}^+ \arrow[r,equal]\arrow[d,"\bar\iota_{M}"'] &
 \mathfrak h_{M}^+ \arrow[r,"i_*"]\arrow[d] &
 \mathfrak h_{M'}^+ \arrow[d,"\bar\iota_{M'}"] \\
 \widehat{\mathfrak h}(M) &
 \widehat{\mathfrak h}(i) \arrow[l,"\mathrm{pr}_1"']\arrow[r,"\mathrm{pr}_2"] &
 \widehat{\mathfrak h}(M') .
\end{tikzcd}
\end{equation}
Here $i_*$ applies $i_-$ to each output. The middle arrow sends $z$
to $(\bar\iota_M z,\bar\iota_{M'}i_*z)$, a compatible pair since
$i$ preserves the contraction. The outside vertical arrows are
quasi-isomorphisms by the proof of Lemma~\ref{lem:iota}, using the
finite genus filtration at weight $w$ in place of the $\hbar$-adic
limit. Thus transfer corresponds to $i_*$ on symmetric tensors.
On Fock spaces $i_*$ preserves the vacuum and intertwines
\eqref{diag:def} for the transported splitting. It carries an
exponential representative of the partition class to one for the
image vertex. Changing the scalar lift affects only the arity-zero
connected coefficient.

The graph trivialization of \cite[Theorem~8.3]{CT} applies with
this support condition. For a graph $\mathbb G$ contributing to $\lambda^w$,
let $k_v$ and $\ell_v$ count the inputs and outputs at $v$.
Stability and the genus formula give
\[
 |V(\mathbb G)|\le\sum_v\bigl(2g(v)-2+k_v+\ell_v\bigr)=w .
\]
The markings bound all output modes. On each directed edge the
receiving vertex selects only finitely many coefficients of $F$.
The same bounds hold in the graph homotopy.

Since $\iota$ raises the input number, projection to one input after
trivialization is a chain map for the differential induced by $b+uB$.
Applying $S$ to the input and $S^{-1}$ to the outputs preserves finite
support. On homology, symplecticity identifies the resulting contraction
with $\bar\iota$ in \eqref{eq:cei}, giving the marked evaluation of the
transported Fock class.

\smallskip
\noindent\emph{Relative transfer.}
Form both cylinders on the two rows simultaneously. The horizontal
endpoint inclusions are $b$-quasi-isomorphisms with compatible graded
splittings. As a graded module the mapping cylinder is the direct
sum of the source, target and shifted source. The interval cylinder
is obtained by tensoring with $J$. Both descriptions are functorial in
the vertical inclusions. The splittings persist on tensor powers and
graded symmetric summands.

At fixed markings take $I,I',O,O'$ to be diagrams of two spaces
related by the vertical inclusions. The kernel and cokernel formulas
above now hold with Hom taken in the category of such diagrams.
The graded splittings ensure that each quotient diagram is an
inclusion $X\hookrightarrow Y$ of acyclic complexes of vector spaces.
The acyclic cokernel $Y/X$ is a direct sum of two-term disks, so
the quotient map splits as a chain map. This gives an isomorphism
of diagrams of $b$-complexes
\[
 (X\hookrightarrow Y)\cong
 (X\xrightarrow{\id}X)\oplus(0\hookrightarrow Y/X).
\]
Both summands contract as diagrams, so both Hom complexes again
contract. The same filtrations and gauge argument transfer the pair
in the algebra of compatible operations, proving the relative assertion.
\end{proof}

Applying Lemma~\ref{lem:vertex-transfer} to \eqref{eq:nodal-roof} via the paired
cylinders gives a vertex $\widehat\beta^Q$ over $R$. Its generic
fiber computes the marked CEI of the original model.

\Needspace{10\baselineskip}
\subsection{The nodal extension theorem}\label{subsec:sink}

\begin{runinresult}{Lemma}{Regularity for degree-one insertions}\label{lem:regularity}
Let $(C_\bullet,b,B)$ be the reduced Hochschild mixed complex of a finite
free cyclic $A_\infty$ algebra of Calabi--Yau dimension three over $R$.
Suppose that
\[
 H_{<0}(C_\bullet,b)=H_{-3}(C_\bullet,b)\oplus H_{-1}(C_\bullet,b)
\]
is free and that the prescribed homogeneous symplectic splitting on
the generic fiber admits integral negative cyclic lifts on a basis of
these groups. Assume Hodge-to-de Rham degeneration and a perfect
homological Mukai pairing over $K$. For $n\ge1$ and $2g-2+n>0$,
the scalar correlator of $n$ insertions of unshifted total degree one
belongs to $R$ whenever their split lifts have ordinary negative
cyclic representatives over $R$.
\end{runinresult}

\begin{proof}
\emph{Eliminating the undirected edges.}
Use the paired model $Q_\bullet=D_\bullet\oplus E_\bullet$ constructed in
Section~\ref{sec:paired}. We choose a chain lift $S$ over $K$ as follows. On $E_\bullet$ take $S=1$. All coefficients of a homogeneous lift
of a nonnegative class have nonnegative degree, so the splitting on
such classes takes values in $D_{\bullet,K}[[u]]$. On this summand,
use degeneration to choose negative cyclic representatives on
homology and extend over contractible pairs in the $b$-complex.
Write
\[
 S=\sum_{j\ge0}u^jS_j,\qquad S_0=1,\qquad |S_j|=2j
\]
in the unshifted grading.

In formulas with $\mu$ we suppress the suspensions of both arguments.
The degree of the Mukai form is zero before the Calabi--Yau shift.
For $j>0$ the only possibly nonzero pairing
$\mu_{Q_\bullet}(S_jx,y)$ is therefore for $j=1$, $x\in D_{1,K}$,
$y\in E_{-3,K}$. It vanishes when $bx=0$ by symplecticity of the
homology splitting, since $S|_{E_\bullet}=1$. Thus all these functionals
factor through $bD_{1,K}\subset D_{0,K}$. Choose degree-three
cycles dual to a basis of $E_{-3,K}$ and extend the functionals
linearly to $D_{0,K}$. They give a map $T\colon D_{0,K}\to D_{3,K}$ into these cycles
with
\[
 \mu_{Q_\bullet}(Tbx,y)=-\mu_{Q_\bullet}(S_1x,y)
 \qquad (x\in D_{1,K},\ y\in E_{-3,K}).
\]
Extend $T$ by zero in all other degrees. The chain-homotopic lift
\[
                    S+(b+uB)uT+uTb
\]
has the same constant coefficient, and the correction on $D_{1,K}$ is
$uTb$. The other possible correction, $u^2BT$, has image in degree
four. After this change every $S_j$ for $j>0$ takes values in the
radical of the chain pairing. The same holds for the positive
coefficients $R_j$ of $S^{-1}$, since $S^{-1}-1=-(S-1)S^{-1}$.
In particular $S$ is symplectic on chains.

In the propagator formula \cite[(2.39)]{ST} each summand pairs
$S_a R_{i+j+1-a}x$ with $y$, where $0\le a\le j$. For $a=0$ the
inverse coefficient has positive index, and for $a>0$ the outer
coefficient does. Thus $H=H^{\rm sym}=0$ and we take its symmetry
homotopy to be zero. The annular loop vanishes since $B D_\bullet$ pairs
trivially with $D_\bullet$ by degree and with $E_\bullet$ by adjointness.
On the remaining directed edges both $F$ and $\Theta$ kill $E_\bullet[u^{-1}]$.
Their unshifted total degrees are two and one, respectively
\cite[Appendix~A]{CT}. Thus a tree edge supplies an input of degree
at least two, and every other internal edge one of degree at least
one, since $D_\bullet$ is connective.

\smallskip
\noindent\emph{Degrees at a sink.}
In \eqref{eq:cei} take the $b$-cycles $S^{-1}\xi_i$, where
$\xi_i\in Q_\bullet[[u]]$ are integral representatives obtained through
\eqref{eq:nodal-roof}. The incoming leg recovers $\xi_n$. At an
output, strict symplecticity moves the inverse splitting across the
mode pairing to recover $\xi_i$. Indeed,
\[
 \langle u^{-i}x,u^j y\rangle_{\rm Muk}
 =\langle u^{-i}x,u^{j+1}y\rangle_{\rm res}
 =\delta_{ij}(-1)^j\mu_{Q_\bullet}(x,y).
\]
Discarding positive output modes leaves this contraction unchanged.
Every test state has unshifted total degree one, so each tested
output has total degree $-1$.

We now determine the degrees required at a vertex. In dimension
three the operation with $k$ inputs and $\ell$ outputs belongs to
$\Hom^c(\Sym^k(L_{\bullet,+}[-5]),\Sym^\ell L_{\bullet,-})[-4]$, with
$L_\bullet=Q_\bullet[3]$ \cite[Appendix~A]{CT}. At genus $h$ and weight
$w=2h-2+k+\ell$, the factor $\hbar^h\lambda^w$ has degree
$4h-2w$. The map before the outer shift therefore has degree
$-1+4-4h+2w=2k+2\ell-1$. Undoing its input shifts and the
Calabi--Yau shifts gives, for each homogeneous term,
\begin{equation}\label{eq:threefold-vertex-degree}
 \sum_{j=1}^{\ell}|y_j|-\sum_{i=1}^k|x_i|
     =(2k+2\ell-1)-5k-3\ell+3k=-\ell-1 ,
\end{equation}
where $|\cdot|$ includes the marking and uses the unshifted
Hochschild grading.

Every remaining graph is directed and acyclic, and every vertex
has an incoming half-edge \cite[Definition~2.6]{ST}. There is just
one external input, so there is a unique source. In a graph with at
least two vertices, choose a sink $v$ distinct from the source.
Every internal edge incident to $v$ enters it, including at least one
edge of the spanning tree. The degrees at $v$ are therefore as follows.
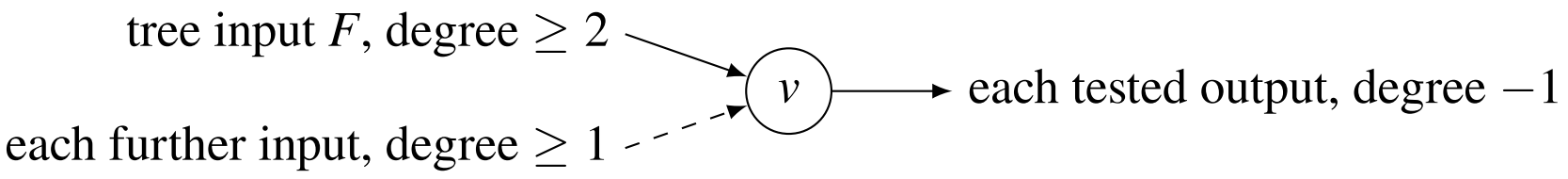
\[
\begin{tikzpicture}[baseline=(v.base),font=\small]
  \node[draw,circle,minimum size=6mm] (v) at (0,0) {$v$};
  \node[anchor=east,align=right] (tree) at (-1.15,0.40)
    {tree input $F$, degree $\geq2$};
  \node[anchor=east,align=right] (other) at (-1.15,-0.40)
    {each further input, degree $\geq1$};
  \node[anchor=west] (legs) at (1.15,0) {each tested output, degree $-1$};
  \draw[->] (tree.east) -- (v);
  \draw[->,dashed] (other.east) -- (v);
  \draw[->] (v) -- (legs.west);
\end{tikzpicture}
\]
The $\ell$ outputs have total degree $-\ell$, including when $\ell=0$.
Equation~\eqref{eq:threefold-vertex-degree} then requires the sum of
the input degrees to be one. The tree input alone exceeds that sum,
so every multivertex contribution vanishes.

\smallskip
\noindent\emph{The surviving vertex.}
The graph with one genus-$g$ vertex and no internal edges has weight one.
Each of the $(n-1)!$ signed permutations of the
outputs projects back to the same symmetric tensor. Their multiplicity
cancels the order of the graph automorphism group in \eqref{eq:cei}.
The remaining vertex, tests and pairing are integral, so the correlator
belongs to $R$. Its reduction modulo $t$ is
\begin{equation}\label{eq:integral-vertex-evaluation}
 \left\langle
   (\widehat\beta^{Q_\bullet}_{g,1,n-1}\bmod t)(\bar\xi_n),
   \bar\xi_1\odot\cdots\odot\bar\xi_{n-1}
 \right\rangle_{\rm Muk},
\end{equation}
where bars denote reduction modulo $t$. For $n=1$ the vertex itself
returns a scalar.
\end{proof}

\Needspace{16\baselineskip}
\begin{theorem}[Extension at a node]\label{thm:main}
Let $f\colon X\to S$ be the base change to $R=\C[[t]]$ of a transverse
projective smoothing over $\C\{t\}$ of a threefold with a single ordinary
double point. Assume that $X_K$ is a strict Calabi--Yau threefold.
Let $\Omega$ be an $R$-generator of $F^3H$ and let $s$ be the splitting
induced in middle degree by a flat,
monodromy-stable symplectic opposite flag $U_\bullet$ satisfying
\[
 F^{p+1}_0\oplus U_{p,0}=H_0\qquad(0\le p\le2).
\]
In all other degrees take the diagonal Hodge splitting.
For $g\ge0$, $n\ge1$ and $2g-2+n>0$, let $I_1,\ldots,I_n$ be
invariant descendant insertions in the extended Hodge lattice
as in Definition~\ref{def:invariant-insertion}. Then
\[
 \big\langle I_1,\ldots,I_n\big\rangle^{\Omega,s}_{g,n}\in R.
\]
If $\Omega$, $s$ and the insertions are defined over $\C\{t\}$, the
fiberwise correlator extends holomorphically to $t=0$.
\end{theorem}

\begin{proof}
Decompose each insertion by total degree. By
Definition~\ref{def:invariant-insertion} each component remains invariant
and only finitely many contribute, so we may take homogeneous insertions.
On a strict Calabi--Yau threefold the only positive total degrees are
one and three. Invariance excludes every nonzero multiple of $[\Omega]$
in degree three by~\eqref{eq:nodal-vanishing-period}. The degrees are
therefore at most one and must sum to $n$ for a nonzero correlator
\cite[Theorem~A.1]{CT}. Thus only degree one contributes at each marking.

Each resulting split class lies in $F^2H\cap\ker N$.
Proposition~\ref{prop:ordinary-invariant-lift} with $p=2$ gives its integral representative. The negative-basis
lifts established for $p=0,1$ supply the other hypothesis of
Lemma~\ref{lem:regularity}. The correlator thus belongs to $R$.

For convergent data, semistable comparison on $Y$ and descent under
$\tau\mapsto-\tau$ identify the localized Deligne bundle with de Rham
cohomology over $\operatorname{Frac}\C\{t\}$. By
Lemma~\ref{lem:smooth-specialization}, the formal correlator is the
Laurent expansion of the meromorphic fiberwise correlator. The latter
is therefore holomorphic, since
$\operatorname{Frac}(\C\{t\})\cap\C[[t]]=\C\{t\}$ inside $K$.
\end{proof}

\Needspace{7\baselineskip}
\begin{remark*}[Gauge invariance of the unary operation]
The sink argument also gives the following independent result.
For $g\ge1$ the functional
$\widehat\beta^{Q_\bullet}_{g,1,0}$ is an $R$-valued cocycle on
the negative cyclic chains $(Q_\bullet[[u]],b+uB)$. Its class is
invariant under degree-zero integral gauge transformations in the
positive weight filtration of Section~\ref{sec:paired}.

In type $(g,1,0)$ a sink distinct from the source has no outputs,
so the same contradiction applies in every external input degree.
Over $K$ the trivialized unary operation is therefore
$\widehat\beta^{Q_\bullet}_{g,1,0}S$. It is $b$-closed because
$\iota$ has no source with zero inputs. Conjugating by $S$ and using
$R\hookrightarrow K$ gives
$\widehat\beta^{Q_\bullet}_{g,1,0}(b+uB)=0$.

In the infinitesimal gauge action, $\Delta$ vanishes, $\iota$
has no unary contribution and the internal differential gives a
coboundary. In a unary bracket the source takes the external input,
so every target input comes from a $\Theta$ edge and has degree
at least one. By \eqref{eq:threefold-vertex-degree} the target
input degrees must sum to one for a Maurer--Cartan vertex and
zero for a gauge vertex, whose Hom degree is one higher.

Only a unary Maurer--Cartan target is possible. Its degree-one input
is $\Theta x$ for a constant mode $x\in D_0$. Since $x$ is a cycle in
$Q_{\bullet,-}$, $F$ makes $\Theta x$ exact over $K$. The target
cocycle thus vanishes on $\Theta x$ over $K$ and hence over $R$.
For a gauge parameter $\gamma$ this argument applies along
$\exp(a\gamma)$. At each weight the path is polynomial in $a$, so
integrating the coboundary from zero to one proves the claim.
\end{remark*}

\subsection{Boundary values on a small resolution}\label{subsec:small-resolution}

The blowup $W=\widetilde X_0$ of the projective central fiber $X_0$
at the node $o$ has exceptional quadric $\mathcal Q=\PP^1\times\PP^1$.
Contracting either ruling gives a small
resolution $\pi\colon Z\to X_0$ in the category of algebraic spaces.
The space $Z$ is smooth and proper over $\C$, and blowing up its
exceptional curve $L\simeq\PP^1$ recovers $W$
\cite[\S5.2, before Corollary~5.11]{KuzSh}. Write $\sigma\colon W\to Z$
for this blowup and $\Omega_Z$ for the
volume form induced by $\Omega|_{X_0}$. It extends across $L$ because
both the form and its inverse, as sections of dual line bundles, extend
across codimension two.

With $V=\im N\subset H_0$ we claim that specialization and
pullback give the following commutative square of filtered spaces.
\[
\begin{tikzcd}[column sep=large]
 H^3(X_0,\C) \arrow[r,"\mathrm{sp}","\sim"'] \arrow[d,two heads,"\pi^*"']
    & \ker N \arrow[d,two heads] \\
 H^3(Z,\C) \arrow[r,"\sim"'] & \ker N/V .
\end{tikzcd}
\]
The specialization map in the top row, identified in
Proposition~\ref{prop:ordinary-invariant-lift},
is an isomorphism of mixed Hodge structures by the exact
sequence of the smoothing \cite[\S4.2, (4.1)]{FLLiminal}. It identifies $W_2H^3(X_0)$
with the line $V$. Pullback by the morphism $\pi\sigma\colon W\to X_0$
kills this line since $W$ is smooth projective and $H^3(W)$ is pure
of weight three. By the blowup formula,
$\sigma^*\colon H^3(Z)\to H^3(W)$ is an isomorphism since $H^1(L)=0$.
We use it to transport the Hodge filtration to $H^3(Z)$.
Thus $\pi^*$ kills $\mathrm{sp}^{-1}V$.

Collapsing $L$ to the node identifies $H^3(Z,L)$ with $H^3(X_0)$.
The exact sequence of the pair gives
\[
 H^2(Z,\C)\longrightarrow H^2(L,\C)\longrightarrow H^3(X_0,\C)
 \xrightarrow{\pi^*} H^3(Z,\C)\longrightarrow 0 .
\]
Since $\dim H^2(L)=1$, the kernel of $\pi^*$ is exactly $\mathrm{sp}^{-1}V$.
This proves the claim by strictness of the Hodge filtration.
It also forces $H^2(Z)\to H^2(L)$ to vanish, so pairing with
$H^2(Z)$ gives $[L]=0$ in $H_2(Z,\C)$.

Put $r=\pi^*\mathrm{sp}^{-1}\colon\ker N\to H^3(Z)$ and
$U=X_0\setminus\{o\}=Z\setminus L=W\setminus\mathcal Q$.
Classes in $H^3(X_0)$ lift to $H^3_c(U)$, so their products can be
integrated on the same exterior in the smoothing and resolution.
Thus $r$ identifies the quotient pairing with the intersection form on $Z$.

By purity $H^3_{\mathcal Q}(W)=H^1(\mathcal Q)(-1)=0$, so restriction
$H^3(W)\to H^3(U)$ is injective. We claim that
\[
                         r(\Omega(0))=\Omega_Z .
\]
Indeed $\Omega(0)\in\ker N$ by~\eqref{eq:nodal-vanishing-period}.
First take a convergent generator. Transport any compact three-cycle
in $U$ using the smooth trivialization outside a Milnor ball disjoint
from the cycle. The limiting period equals that of
$\mathrm{sp}^{-1}(\Omega(0))$ by restriction in the specialization
map, and that of $\Omega_Z$ by smooth convergence on $U$. Equality
on $U$ gives equality on $W$ and hence on $Z$. Changing to a formal
generator scales both sides by the value of the unit at zero.

The opposite flag of Section~\ref{sec:geometric-input} induces the flag
\[
 U^Z_0=r(U_{0,0}),\qquad
 U^Z_1=U_{1,0}/V,\qquad
 U^Z_2=(U^Z_0)^\perp
\]
on $H^3(Z)$. Indeed, $U_{1,0}$ is Lagrangian and contained in
$\ker N=V^\perp$, so it contains $V$. Since $V\subset F^1_0$ and
$V\cap F^2_0=0$, the opposite decompositions descend to the quotient.
Write $s_Z$ for the resulting splitting in middle degree, extended
by the diagonal splitting in even degrees.

To justify the diagonal splitting, recall that the node is rational.
Thus $R\pi_*\OO_Z=\OO_{X_0}$ and $H^1(Z,\OO_Z)=H^2(Z,\OO_Z)=0$.
The projective blowup along $L$ has the same vanishings. Hodge symmetry,
duality and the blowup formula put the even cohomology of $Z$ in
diagonal bidegrees.

\begin{remark*}
The relation $[L]=0$ rules out a K\"ahler form on $Z$, since its integral
over $L$ would be positive. In fact $Z$ cannot be a scheme. Otherwise
in an affine neighborhood of a point of $L$ we could choose a function
whose restriction to $L$ has a simple zero there. The closure of its
zero divisor would be an effective Cartier divisor on the smooth scheme
$Z$ meeting $L$ properly and with positive degree, contrary to $[L]=0$.
\end{remark*}

For the CEI we use the algebraic dg category $\Perf(Z)$. The blowup
formula \cite[Corollary~5.11]{KuzSh}, \cite[Corollary~6.10]{BerSch}
gives a semiorthogonal decomposition
\[
 \Perf(W)=
 \big\langle \mathcal B,\sigma^*\Perf(Z)\big\rangle,
 \qquad \mathcal B\simeq\Perf(L).
\]
Thus $\Perf(Z)$ is smooth and proper, with a generator obtained by
projection from $\Perf(W)$. Its mixed complex is a direct summand,
so it inherits Hodge-to-de Rham degeneration. On Hochschild, negative
cyclic and periodic homology $\sigma^*$ is split injective and is an
isomorphism in odd degrees since $\Perf(L)$ contributes only even
degrees. Diagonal Hodge types on $W$ concentrate even Hochschild
homology in degree zero, making the even splitting unique.
In each odd degree the filtered comparison on $W$ identifies periodic
homology with $H^3(W)$ since $H^1(W)=H^5(W)=0$. We use untwisted
HKR for pullbacks. Positive Todd terms on $H^3(W)$ vanish in
$H^5(W)$ or above the top degree.

Full faithfulness of $\sigma^*$ preserves the Mukai pairing, since
the diagonal Hom bimodule restricts to that of $\Perf(Z)$.
To compare traces, take $a\in H^3(Z,\OO_Z)$ acting on $\OO_Z$.
Its pullback acts on $\OO_W$ and represents $\sigma^*a$ under HKR. Then
\[
 \langle\sigma^*\Omega_Z,\sigma^*a\rangle_{\rm Muk}
 =\Tr_W\bigl(\sigma^*(\Omega_Z a)\bigr)
 =\Tr_Z(\Omega_Z a).
\]
In the first equality \cite[Theorem~0.1(1) and Remark~0.1]{TuComparison},
both signs are positive since $3(3+1)/2$ is even and $\sigma^*a$ has
form degree zero. Reversing the arguments as in \cite[Lemma~3.16]{AT}
introduces two cancelling signs from the cup product and the involution.
The last equality uses $\deg\sigma=1$.
Since the volume class has odd degree, $s_Z$ satisfies unitality.
Thus $(\Omega_Z,s_Z)$ defines the marked CEI of
$\Perf(Z)$ \cite[Remark~3.15 and \S5.6]{AT}.

For an invariant insertion $\alpha$ of unshifted total degree one,
its split lift lies in $F^2H\cap\ker N$. Evaluate this lift at the origin
and take its image in $F^2H^3(Z)$ under the diagram above. Write
$\alpha_Z$ for the descendant insertion obtained by expressing this class
in the splitting $s_Z$ with the convention $\psi=-u$.

\Needspace{9\baselineskip}
\begin{theorem}[Specialization to a small resolution]\label{thm:small-resolution}
Under the hypotheses of Theorem~\ref{thm:main}, let $n\ge1$ and
$2g-2+n>0$. For invariant insertions $\alpha_1,\ldots,\alpha_n$ of
unshifted total degree one, the extended correlator satisfies
\begin{equation}\label{eq:small-resolution-limit}
 \left.\big\langle\alpha_1,\ldots,\alpha_n\big\rangle^{\Omega,s}_{g,n}
 \right|_{t=0}
 =
 \big\langle\alpha_{1,Z},\ldots,\alpha_{n,Z}
 \big\rangle^{\Omega_Z,s_Z}_{g,n}.
\end{equation}
\end{theorem}

\begin{proof}
By \eqref{eq:integral-vertex-evaluation}, the value at zero is a
single vertex evaluated on the reduced insertions. To compare this
vertex with the one on $Z$, we realize pullback by an inclusion of
paired complexes, even though $r$ kills $V$ on cohomology.

\smallskip
\noindent\emph{The cyclic inclusion.}
Write $M_{\mathrm{sp}}=M/tM$ for reduction modulo $t$.
By Lemma~\ref{lem:open}, $A=\mathcal A_{\mathrm{sp}}$ is a cyclic
model for the restricted generator $\mathcal E_0$ on $X_0$.
Since $\mathbf R\pi_*\OO_Z=\OO_{X_0}$, the projection formula makes
$\pi^*$ fully faithful. Take a strictly unital minimal model
$\mathcal M$ of $\pi^*\mathcal E_0$ and a generator of $\Perf(Z)$.
On the first object, pullback is represented by a strictly unital
$A_\infty$ quasi-isomorphism from $A$ \cite[Lemma~4.1 and
Proposition~4.12]{COS}. Its linear term is invertible by minimality.
Extending this change of coordinates by the identity on the other
morphism spaces realizes $A$ as a full subcategory of $\mathcal M$.

By \eqref{eq:nodal-negative-hh} and the coefficient sequence for $t$,
$\HH_i(A)=H_i(C,b)/tH_i(C,b)$ for $i\le0$. In particular
$\HH_{<-3}(A)=0$, so the higher cyclic columns contribute nothing
in degrees $-3,-2$. The unital quotient removes only positive-degree
units \cite[(18) and Proposition~3.3]{AT}. Thus it suffices to compare
the trace classes on $\mathrm{HC}^{\rm un}_{-3}(A)\cong\HH_{-3}(A)
=H^3(X_0,\OO_{X_0})$. Here they agree by crepancy and transitivity
of the Serre trace.

Consequently the strong homotopy inner product on $\mathcal M$ for
$\Omega_Z$ restricts to the constant form on $A$ up to a coboundary
\cite[Lemma~3.6 and Proposition~3.7]{AT}. Extend a primitive by zero
on words leaving $A$, which preserves the cyclic and unit relations.
Subtracting its coboundary makes the forms agree on $A$ without
changing the constant term, by minimality. In the unital Darboux
construction \cite[Lemma~3.8 and Proposition~3.9]{AT}, the primitive
of the remaining higher terms vanishes on words in $A$. Fullness and
nondegeneracy then force the generating vector field to vanish there,
so the flow fixes $A$ pointwise.

We obtain a paired inclusion $C_{\mathrm{sp}}\hookrightarrow C_Z$
of Hochschild complexes inducing $\pi^*$. For the positive-boundary
ribbon graphs, the inputs determine all object labels. By fullness
the vertices on $C_Z$ therefore restrict to those on $C_{\mathrm{sp}}$
\cite[proof of Proposition~5.1, diagram of surface actions]{AT}.

\smallskip
\noindent\emph{The insertions.}
By Proposition~\ref{prop:ordinary-invariant-lift}, a split lift
$\gamma$ specializes to a cycle with periodic class
$z=\mathrm{sp}^{-1}(\gamma(0))$. Its image on $W$ restricts to $z|_U$,
since $\pi\sigma$ is the identity on $U$ and the mixed complex
comparison respects restriction and reduction on affine charts
\cite[diagram~(1) and Theorem~4.7]{ChenTu}.
Since $H^3(W)\to H^3(U)$ is injective and $\sigma^*$ is an isomorphism
in degree three, the image on $Z$ is $\pi^*z=r(\gamma(0))$.
By degeneration this determines the negative cyclic class on $Z$.
In particular, the reduced insertions pull back to the prescribed
$s_Z$-lifts of the $\alpha_{i,Z}$.

The same argument applies to the lifts in degrees $-3,-1$.
Write $D,P,E$ for the reductions in \eqref{eq:nodal-roof}.
The opposite lifts identify $E$ with
$U_{0,0}\oplus(F^1_0\cap U_{1,0})$. Since $V\subset F^1_0\cap U_{1,0}$
and $V\cap F^2_0=0$, the induced flag on $Z$ gives
\[
 0\longrightarrow V\longrightarrow E
   \xrightarrow{\pi^*} E_Z:=H_{<0}(C_Z,b)\longrightarrow0 .
\]
Here $V$ lies in degree $-1$, and its lifts become negative cyclic
boundaries on $Z$.

\smallskip
\noindent\emph{Transfer of the vertex.}
Choose a basis of $E$ adapted to $V$ and let $P_V\subset P$ be the
corresponding resolution. To keep the vertical maps injective, put
$P'=\operatorname{Cone}(P_V\hookrightarrow P)$ and
$E'=\operatorname{Cone}(V\hookrightarrow E)$. We extend the reduced
diagram \eqref{eq:nodal-roof} as follows.
\[
\begin{tikzcd}[column sep=large,row sep=1.7em]
 C_{\mathrm{sp}} \arrow[d,hook] & D\oplus P \arrow[l] \arrow[r] \arrow[d,hook]
   & Q_{\mathrm{sp}}=D\oplus E \arrow[d,hook,"j"]\\
 C_Z & D_Z\oplus P' \arrow[l] \arrow[r]
   & Q_Z=D_Z\oplus E'.
\end{tikzcd}
\]
Extend $D$ to a connective semifree resolution $D_Z$ of
$\tau_{\ge0}C_Z$ as in Section~\ref{sec:paired}. The augmentation
extends to the cones. For the left arrow, choose a negative cyclic
primitive $\sum_j u^jh_j$ on $Z$ for each basis lift from $V$.
Then $x_j\mapsto h_j$, extended by graded $\Lambda$-linearity,
is a mixed nullhomotopy of $P_V\to C_Z$. Both lower arrows are
$b$-quasi-isomorphisms since $H_*(P',b)=H_*(E',b)=E_Z$.

The pairing homotopies of Section~\ref{sec:paired} can be chosen
relative to the top row. Pull back the pairing on $D_Z$ and set it
to zero on $E'$. On $P'\otimes\overline{P'}$ the nullhomotopy exists
by isotropy of the $s_Z$-lifts and contractibility of
$\operatorname{Cone}(\id_{P_V})$.
Its difference from the prescribed homotopy on $P\otimes\overline P$
is odd and hence exact, since the resolution of $E\otimes\overline E$
has only even generators. A graded splitting extends the primitive.

For the cross term, semifreeness gives a quasi-isomorphism
\[
 \Hom_\Lambda(D_Z\otimes\overline{E'},\C)
 \longrightarrow \Hom_\Lambda(D_Z\otimes\overline{P'},\C).
\]
The same holds on the kernels of restriction to the upper row, since
restriction is graded surjective. The obstruction to extending the
form and its homotopy is therefore a coboundary in the cone of this
last map. Take the signed transpose for the opposite block.

Lemma~\ref{lem:vertex-transfer} now gives compatible vertices on the
right. We may take the upper one to be $\widehat\beta^Q\bmod t$,
since a gauge parameter extends along $j$ by projecting inputs and
including outputs. Thus for representatives $\xi_i$ as in
\eqref{eq:integral-vertex-evaluation},
\[
 \widehat\beta^{Q_Z}_{g,1,n-1}(j_+\bar\xi_n)
 =j_-^{\odot(n-1)}
   \bigl((\widehat\beta^Q_{g,1,n-1}\bmod t)(\bar\xi_n)\bigr).
\]
By the diagram, $j_+\bar\xi_i$ represents the split lift of $\alpha_{i,Z}$.
Take the identity chain splitting on $E'$. The extra contractible pair
has $B=0$ and degrees $-1,0$, so it pairs trivially with the images
of the $S_j$ on $D_Z$ for $j>0$, all of degree at least two.
The argument of Lemma~\ref{lem:regularity} therefore leaves only the
displayed vertex on $Z$. Since $j$ preserves the pairing, testing its
outputs against $j_+\bar\xi_1,\ldots,j_+\bar\xi_{n-1}$ gives
\eqref{eq:integral-vertex-evaluation}, as required.
\end{proof}

\Needspace{8\baselineskip}
\subsection{The conifold gap and the genus-one residue}\label{subsec:conifold-gap}

We now work with the convergent family of Theorem~\ref{thm:main}
and its flat opposite flag. Choose a flat complex cycle $\gamma$
whose Poincar\'e dual spans $U_0$. It is single-valued
since $U_0\subset\ker N$. Its period is nonzero at the origin because
$U_{0,0}$ is transverse to $F^1_0=(F^3_0)^\perp$. Dividing any
convergent generator by its period on $\gamma$ gives the unique
generator $\Omega$ with $\int_\gamma\Omega=1$. Put
\[
 t_c=\int_\delta\Omega,\qquad
 w=\nabla_{t_c\partial_{t_c}}\Omega,\qquad I=[w]+[\Omega]\psi .
\]
The vanishing period $t_c$ is a local coordinate by
\eqref{eq:nodal-vanishing-period}. Logarithmic Griffiths transversality
gives $w\in F^2H$, and differentiating the normalizing period gives
$w\in U_0^\perp=U_2$. Thus the opposite flag lifts $[w]\in\Gr_F^2H$
to $w$. Since $\psi=-u$, the split lift of $I$ in de Rham degree
three is $w-\Omega$. Its period on $\delta$ is
$t_c\partial_{t_c}t_c-t_c=0$. Hence $I$ is invariant and has
unshifted total degree one.

At the origin the residue of the Gauss--Manin connection kills
$\Omega(0)$ since its vanishing period is zero. Thus $w(0)=0$.
By $r(\Omega(0))=\Omega_Z$ in Section~\ref{subsec:small-resolution},
the image of $w-\Omega$ at the origin is $-\Omega_Z$ on either
small resolution. It represents
$I_Z=[\Omega_Z]\psi$. For every $g\ge1$, Theorem~\ref{thm:main}
gives the first assertion below and Theorem~\ref{thm:small-resolution}
gives the second.
\begin{equation}\label{eq:invariant-one-point}
 \langle I\rangle^{\Omega,s}_{g,1}\in\C\{t_c\},\qquad
 \langle I\rangle^{\Omega,s}_{g,1}(0)
   =\big\langle[\Omega_Z]\psi\big\rangle^{\Omega_Z,s_Z}_{g,1}.
\end{equation}

\begin{corollary}[Categorical conifold gap and constant term]\label{cor:gap}
For $g\ge2$ the vacuum $F_g^c$ in the period-one frame above has the form
\[
 F_g^c=a_g\,t_c^{\,2-2g}+G_g(t_c),
 \qquad a_g\in\C,\quad G_g\in\C\{t_c\}.
\]
For either small resolution $Z$ with the induced volume form and splitting,
the constant term is $G_g(0)=F_g^{Z,\Omega_Z,s_Z}$.
\end{corollary}

\begin{proof}
Write $D=t_c\partial_{t_c}$, $P=[\Omega]\psi$ and
$C_g=\langle[w]\rangle_{g,1}$. We first justify the marked divisor
equation on the punctured disc. By Lemma~\ref{lem:smooth-specialization}
we may work over $\C[[t_c-a]]$
at each smooth point $a\ne0$. In Lemma~\ref{lem:open} choose bases
of $\Ext^0$ and $\Ext^1$ with the unit among the former, and the
trace-dual bases in degrees three and two. The cyclic pairing is
then constant as required in \cite[(6.9)]{ST}.

Under the comparison of \cite[Theorem~0.1(3) and Remark~0.3]{TuComparison}
the Getzler connection becomes the Gauss--Manin connection. This
comparison passes to the cyclic model by Morita invariance
\cite[Theorem~3.32 and Corollary~4.13]{Sheridan} and
\cite[Lemma~6.3]{ST}. One can check the identity over the fraction
field, since the cyclic lattices are free in each degree.
Put $V_p=F^pH\cap U_p$ on the punctured disc, with $V_{-1}=0$.
Flatness of $U_p$ and Griffiths transversality give
\[
 \nabla_D V_p\subset F^{p-1}H\cap U_p=V_{p-1}\oplus V_p .
\]
In the split coordinates $u^{-p}V_p$ the connection thus involves
only $u^{-1}$ and $u^0$. The even splitting is flat. This proves
admissibility in the sense of \cite[(6.12)]{ST}. Since
$\nabla_D\Omega=w\in V_2$, the split derivative of $[\Omega]$ is
$u^{-1}[w]$. Multiplying by $\psi=-u$ and projecting to nonnegative
powers of $u$ gives $\nabla_D^{s,+}P=-[w]$.

Apply the divisor equation with the single marked insertion $P$,
and the dilaton equation with the single marked insertion $[w]$
\cite[Theorems~6.5 and~3.5]{ST}. Both insertions are even after
the Calabi--Yau shift, so we obtain
\[
 (2g-1)C_g=\langle[w],P\rangle_{g,2}
          =D\langle P\rangle_{g,1}+C_g .
\]
Since $\langle P\rangle_{g,1}=(2g-2)F_g^c$, this gives $DF_g^c=C_g$.
The first part
of \eqref{eq:invariant-one-point} now gives
\[
 (t_c\partial_{t_c}+2g-2)F_g^c=\langle I\rangle_{g,1}\in\C\{t_c\}.
\]
Up to sign, the left side is the Euler defect of~\cite{FCCZ}.
By Lemma~\ref{lem:smooth-specialization} applied to $P$, the vacuum
$F_g^c$ is meromorphic. Write $F_g^c=\sum_k c_k t_c^k$.
Since $\langle I\rangle_{g,1}$ is holomorphic, $(k+2g-2)c_k=0$
for $k<0$. Thus the only possible negative power is $t_c^{2-2g}$.
At $k=0$ the
second part of~\eqref{eq:invariant-one-point} and dilaton normalization give
\[
 (2g-2)G_g(0)=\langle I\rangle_{g,1}(0)
             =(2g-2)F_g^{Z,\Omega_Z,s_Z}.\qedhere
\]
\end{proof}

\Needspace{14\baselineskip}
\begin{corollary}[Genus-one residue]\label{cor:genus-one-residue}
In the same frame the genus-one primary differential
\[
 \big\langle[\nabla_{\partial_{t_c}}\Omega]\big\rangle^{\Omega,s}_{1,1}\,dt_c
\]
has a simple pole at $t_c=0$ with residue $-1/12$.
\end{corollary}

\begin{proof}
The genus-one unit descendant equals $-\chi/24$ in the shifted
Hochschild convention \cite[\S7.4.2, after (7.18)]{ST}. This
calculation uses the supertrace of the identity on $\HH_\bullet[3]$.
It applies to either splitting here, since the positive marking
annihilates the loop graph with a zero-marked pair of pants.
For $Z$ the Hochschild Euler
characteristic equals the topological one by the two blowup formulas
in Section~\ref{subsec:small-resolution}. By the definition of $I$,
\[
 t_c\big\langle[\nabla_{\partial_{t_c}}\Omega]\big\rangle_{1,1}
   =\langle I\rangle_{1,1}-\langle[\Omega]\psi\rangle_{1,1}.
\]
The first part of \eqref{eq:invariant-one-point} gives holomorphy
of the right side, hence at most a simple pole for the differential.
The second part evaluates the residue as $(\chi(X_t)-\chi(Z))/24$.
The smoothing
and the resolution have the same exterior and boundary link. Their
local pieces retract onto $S^3$ and $\PP^1$, respectively, so
$\chi(Z)-\chi(X_t)=2$. The residue is therefore $-1/12$.
\end{proof}

\section{Computations of the mirror quintic family}\label{sec:mirror-quintic}

Take the quotient of the Dwork pencil
\[
 \sum_{i=0}^4 x_i^5-5t\prod_{i=0}^4x_i=0
\]
by the diagonal fifth roots of unity of product one, modulo scalars.
Let $X_t$ be the strict transform of the quotient fiber in the crepant
toric resolution of \cite[Lemma~3.3]{EFM}. We use the mirror coordinate
$z=(5t)^{-5}$ \cite{COGP}. The points $t=\infty,1,0$ lie over
$z=0,5^{-5},\infty$, respectively.
Write $H=\mathcal H^3$ for the extended middle de Rham bundle.
The middle Hodge numbers are $(1,1,1,1)$.

On a smooth finite mirror fiber $X_t$, the \emph{residue frame} $\eta^{\mathrm{res}}$
is induced by the Griffiths residue along the Dwork hypersurface,
\[
 \operatorname{Res}\!\left(
 \frac{\sum_{i=0}^4(-1)^i x_i\,
  dx_0\wedge\cdots\wedge\widehat{dx_i}\wedge\cdots\wedge dx_4}
 {\sum_{i=0}^4 x_i^5-5t\,x_0x_1x_2x_3x_4}
 \right).
\]
This frame is nonzero at Fermat. Under the deck transformation $t\mapsto\zeta t$, $\zeta^5=1$,
the residue pulls back to $\zeta^{-1}\eta^{\mathrm{res}}$.
Thus the Picard--Fuchs frame
$\eta^{\mathrm{PF}}=-5t\,\eta^{\mathrm{res}}$ is invariant
\cite[Definition~3.15 and Remark~3.16]{EFM}.

At each boundary point we fix a common local frame $\Omega$ of
$F^3\mathcal H^3$ for the splittings being compared. Write
$F_g^{\rm BT}$ for the scalar vacuum in the Blanc--To\"en splitting,
whose opposite flag is $U_p^{\rm BT}=\overline{F^{3-p}}$ for $0\le p\le2$.
For $g\ge2$ the intrinsic section is $F_g^{\rm BT}\Omega^{\otimes(2g-2)}$
\cite[\S\S1.1, 7.2]{ST}.

\Needspace{15\baselineskip}
\begin{proposition}[Change of splitting for the vacuum]\label{prop:change-of-splitting}
Let $s_0$ and $s_1$ be homogeneous symplectic splittings that agree
outside middle cohomology. For $g\ge2$, the vacuum potentials in a
common volume frame $\Omega$ satisfy
\[
 F_g^{s_1}=F_g^{s_0}+
 \sum_{[G]}\frac{(-1)^{b_1(G)}}{|\operatorname{Aut}(G)|}
 \left(\bigotimes_{v\in V(G)}
   \langle\,\cdot\,\rangle^{\Omega,s_0}_{g(v),\operatorname{val}(v)}\right)
 \left(\bigotimes_{e\in E(G)}\mathcal P_e\right).
\]
The sum runs over isomorphism classes of connected stable graphs of
genus $g$ with no legs and at least one edge. For each edge
$e=\{h,h'\}$, insert $\mathcal P_e=\mathcal P(-\psi_h,-\psi_{h'})$
in the two slots indexed by its half-edges, where
\[
 \mathcal P(u,v)=
 \frac{S(u)M^{-1}S(v)^{\rm t}-M^{-1}}{u+v},
 \qquad \mathcal P_{00}=\mathcal P(0,0)=S_1M^{-1}.
\]
Here $S(u)=\widetilde s_0^{-1}\widetilde s_1=1+uS_1+\cdots$,
where tildes denote $u$-linear extension, and $M$ is the matrix of
$\mu$ on the shifted middle cohomology.
\end{proposition}

\begin{proof}
This follows from Givental equivariance for $S^{-1}$
\cite[\S3.3 and Proposition~6.13]{CT} and the dilaton argument in
\cite[proof of Lemma~7.6]{ST}, with the sign
$(-1)^{|E(G)|+|V(G)|+1}=(-1)^{b_1(G)}$ in the conventions of
Section~\ref{subsec:graph-formula}.
\end{proof}

In particular, if each vertex of type $(h,n)$ is $O(r^{2-2h-n})$ and
each edge is $O(\varepsilon)$, a genus-$g$ vacuum graph with $e$
edges is $O(r^{2-2g}\varepsilon^e)$.

\smallskip
\noindent\emph{Limits of the opposite flag.}
In the holomorphic limit we fix the holomorphic parameter and let
the independent conjugate parameter approach the boundary. On the
diagonal the parameters remain complex conjugates. We use the same
reduced limit formula in both cases.

At a unipotent boundary point with coordinate $\xi$, write
$F=e^{\tau N}\Phi(\xi)$, where $\tau=(2\pi i)^{-1}\log\xi$,
$N=\log T$ and $\Phi(0)=F_\infty$. Let $I^{a,b}$ be the Deligne
bigrading of the limiting mixed Hodge structure. By
\cite[(1.21)--(1.22) and Remark~1.23]{HP},
\[
 e^{\sigma N}\overline{\Phi^{3-p}(\bar w)}
   =\overline{\bigoplus_{b\le p} I^{a,b}}+O(|\sigma|^{-1})
\]
in a local chart of the flag variety. For the holomorphic limit in a
flat frame take $\sigma=-(2\pi i)^{-1}\log w$ with $w\to0$ in a sector.
On the diagonal in the Deligne frame take $w=\bar\xi$ and
$\sigma=\bar\tau-\tau$. The estimate for the nilpotent orbit persists
since $e^{\sigma N}$ is polynomial in $\sigma$ and
$\Phi(\bar w)-F_\infty=O(|w|)$ in local coordinates.
When the limiting flag is opposite, projection gives the same estimate
for the change of splitting from this flat flag. In particular each
edge is $O(|\sigma|^{-1})$. At a fixed smooth fiber, only the edgeless
graph survives the holomorphic limit.

\subsection{Large complex structure}

At $z=0$ the monodromy has a single unipotent Jordan block and the
limit is Hodge--Tate \cite[(3.32)--(3.33)]{HKQ},
\cite[Lemma~4.3]{EFM}. The reduced limit for $\xi=z$ is therefore the
weight flag $U^W_p=W_{2p}$, opposite to $F_\infty$. It defines an
extending symplectic splitting in the sense of Definition~\ref{def:split}.
For $F_g^W$ and $F_g^{\rm BT}$ we use the period-one frame on the
invariant cycle $\gamma_0$ \cite[(5.8) and Proposition~5.5]{EFM},
\[
  \Omega=\frac{\eta^{\mathrm{PF}}}{I_0(z)},\qquad
  I_0(z)=\int_{\gamma_0}\eta^{\mathrm{PF}}
        =\sum_{k\ge0}\frac{(5k)!}{(k!)^5}\,z^k .
\]
On the dense torus, $y_i=x_i^5/\prod_j x_j$ for $1\le i\le4$ give
the standard Landau--Ginzburg pencil of $\PP^4$,
$\sum_{i=1}^4 y_i+(y_1y_2y_3y_4)^{-1}=5t$.
Its compactification on the chosen toric resolution is projective
and strictly semistable at infinity
with anticanonical central fiber \cite[Theorem~1 and \S3]{Prz},
\cite[Definition~2.1 and Proposition~3.6]{DHKOP}. The blowup centers
restrict to Cartier divisors on the finite members, leaving $X_t$
unchanged. Over the disc the central fiber is principal, so the
relative dualizing line is trivial. Its direct image is generated by
$\Omega$, which therefore generates the line itself.

Theorem~\ref{th:main-semistable} gives holomorphy of the marked
correlators in the weight splitting and hence of $F_g^W$. The frame and weight flag are
deck-invariant, so $F_g^W$ descends to $z$. It is the holomorphic
limit of $F_g^{\rm BT}$. On the diagonal $|\sigma|=\pi^{-1}\log(1/|z|)$,
so Proposition~\ref{prop:change-of-splitting} gives
\begin{equation}\label{eq:mirror-mum}
 F_g^{\rm BT}(z,\bar z)=F_g^W(z)+
 O\!\left(\frac{1}{\log(1/|z|)}\right)
 \ \longrightarrow\ F_g^W(0).
\end{equation}

\subsection{The conifold}\label{subsec:mirror-conifold}

At $t=1$ the mirror has a single transverse node
\cite[Lemmas~3.2--3.3]{EFM}. The limiting Hodge types are
$(3,0),(2,2),(1,1),(0,3)$, with $V=\im N=\C a_\delta$ of type
$(1,1)$ \cite[Lemma~4.6]{EFM}. Thus the reduced limit for $\xi=t-1$ gives the flat opposite
\[
 U^c_0=\overline{F_\infty^3},\qquad
 U^c_1=U^c_0+V,\qquad U^c_2=(U^c_0)^\perp .
\]
It is monodromy-stable and opposite to $F_\infty$ since the images
of $F_\infty^3$ and $U^c_0$ span the two Hodge lines of $\ker N/V$.

Choose a flat cycle $\gamma_c$ dual to a generator of $U^c_0$, scaled
so that $\int_{\gamma_c}\eta^{\mathrm{res}}$ tends to one
\cite[Theorem~4.8]{EFM}. For $F_g^{\rm BT}$ and its holomorphic limit
$F_g^c$ in this polarization \cite[\S3.5]{HKQ}, take
\[
 \Omega=\frac{\eta^{\mathrm{res}}}{\int_{\gamma_c}\eta^{\mathrm{res}}},
 \qquad x=t_c=\int_\delta\Omega .
\]
For $g\ge2$, Corollary~\ref{cor:gap} gives
\begin{equation}\label{eq:mirror-conifold}
 (x\partial_x+2g-2)F_g^c\in\C\{x\},\qquad
 F_g^c=a_g x^{2-2g}+G_g(x),\quad G_g\in\C\{x\}.
\end{equation}
Here $G_g(0)$ is the vacuum of either small resolution in the induced
frame and splitting.

\begin{remark*}
The small resolution is rigid and non-K\"ahler, with
$(h^{1,1},h^{2,1})=(101,0)$ \cite[(4.11) and \S4.2.1]{Collins}. The mirror spectrum
$(0,101)$ excludes a compact K\"ahler mirror and does not occur in the
abelian Landau--Ginzburg orbifolds of central charge nine classified
in \cite{KreuzerSkarke}. A gauged linear sigma model mirror might
give an A-model interpretation of $G_g(0)$.
\end{remark*}

\Needspace{10\baselineskip}
\begin{lemma}[Vertex bound at the conifold]\label{lem:conifold-vertex-bound}
Let $U_\bullet$ be any monodromy-stable flat symplectic opposite
transverse at the node as in Theorem~\ref{thm:main}. Normalize
$\Omega$ to have period one on a cycle $\gamma$ dual to a generator
of $U_0$ and put $x=\int_\delta\Omega$. For stable $(h,n)$ with
$n\ge1$ and regular sections $\alpha_i$ of the graded middle Hodge
bundle, the corresponding flat splitting $s$ satisfies
\[
 x^{2h-2+n}\,
 \big\langle\alpha_1\psi^{k_1},\ldots,\alpha_n\psi^{k_n}
 \big\rangle^{\Omega,s}_{h,n}\in\C\{x\}.
\]
For $n=0$ the same bound on the vacuum follows from
Corollary~\ref{cor:gap}.
\end{lemma}

\begin{proof}
Since $U_1$ is Lagrangian in $H$ and lies in $V^\perp$, it contains
$V$. Since $V\subset F^1_0$ and $U_0$ is opposite to $F^1$ at zero,
$U_1=U_0+V$ in this rank-four variation.
The derivative $\nabla_{\partial_x}\Omega$ is regular since the
residue kills $\Omega(0)$. Its class $A$ generates $\Gr_F^2H$
by \cite[Lemma~3.17 and Theorem~4.8]{EFM}, and its zero
$\gamma$-period makes it the split lift of $A$.
The periods $1,x$ on $\gamma,\delta$ have zero second derivatives,
so $\nabla_{\partial_x}^2\Omega\in F^1\cap U_1^\perp=F^1\cap U_1$.
Hence $\nabla_{\partial_x}^{s,+}A=0$, and the divisor equation
\cite[Theorem~6.5]{ST} gives, for stable $(h,n)$ with $n\ge1$,
\[
 \langle A^{n+1}\rangle_{h,n+1}=\partial_x\langle A^n\rangle_{h,n}.
\]
Here powers denote repeated insertions. In genus zero the initial
three-point function is the Yukawa coupling
\cite[after (7.18)]{ST}, with a simple pole by \cite[(4.5)]{EFM}.
In genus one use Corollary~\ref{cor:genus-one-residue}, and for
$h\ge2$ start with $\langle A\rangle_{h,1}=\partial_x F_h$
in the given splitting as in the proof of Corollary~\ref{cor:gap}. Each derivative raises the pole order
by at most one.

For descendants, the dimension formula \cite[Theorem~A.1]{CT}
requires $\sum_i(|\alpha_i|-2k_i)=n$. Remove primary units by the
string equation. All remaining degrees are at most one, hence equal
to one, with regular basis $A,[\Omega]\psi$. The dilaton equation
then reduces to the divisor case \cite[Theorems~3.5 and~5.1]{ST}.
Each removal decreases the valence. The initial unit and dilaton values in types $(0,3)$ and $(1,1)$
are the regular Mukai pairing and $-\chi/24$, respectively
\cite[\S7.4.2]{ST}.
\end{proof}

\Needspace{11\baselineskip}
\begin{proposition}[Conifold limit in the complex-conjugate splitting]
\label{prop:mirror-conifold-bt}
Let $g\ge2$. Use the volume form with $\int_{\gamma_c}\Omega=1$ and
the coordinate $x=\int_\delta\Omega$. Put $L=\log(1/|x|)$. As $x\to0$
with $\bar x$ its complex conjugate,
\begin{equation}\label{eq:mirror-conifold-bt}
 F_g^{\rm BT}(x,\bar x)=F_g^c(x)
   +O\!\left(\frac{|x|^{2-2g}}{L}\right),\qquad
 x^{2g-2}F_g^{\rm BT}(x,\bar x)=a_g+O(L^{-1}).
\end{equation}
Thus $x^{2g-2}F_g^{\rm BT}$ extends continuously to $x=0$ with value $a_g$.
\end{proposition}

\begin{proof}
Since $x$ has a simple zero at $t=1$, the diagonal estimate for
the opposite flag gives $\mathcal P=O(L^{-1})$. By
Lemma~\ref{lem:conifold-vertex-bound} and
Proposition~\ref{prop:change-of-splitting}, each graph with $e>0$
edges contributes $O(|x|^{2-2g}L^{-e})$. The edgeless graph contributes
$F_g^c$, so \eqref{eq:mirror-conifold} gives the result.
\end{proof}

\subsection{The Fermat orbifold point}

On the smooth cover at $t=0$ take $\Omega=\eta^{\mathrm{res}}$ for
both splittings. The canonical equivariant splitting of
\cite[Theorems~3.1, 5.7 and \S5.8]{TuSaitoII} agrees at Fermat with
the Hodge decomposition. Indeed $x_4\mapsto\zeta x_4$ for a primitive
fifth root $\zeta$ acts on $H^{3-j,j}$ by the distinct characters
$\zeta^{j+1}$ \cite[\S7, before Lemma~7.1]{EFM}. Thus
\[
 U^{\rm orb}_p(0)=\bigoplus_{a=0}^p H^{a,3-a}(X_0)
    =\overline{F^{3-p}(0)}=U^{\rm BT}_p(0).
\]
Parallel transport gives the orbifold opposite
\cite[(3.57)--(3.58)]{HKQ}. Its correlators are holomorphic by
Lemma~\ref{lem:smooth-specialization}. In a flat frame $F^p(t)$ and $\overline{F^{4-p}(\bar w)}$
remain complementary near $(t,w)=(0,0)$. Proposition~\ref{prop:change-of-splitting}
therefore gives a holomorphic function $H_g(t,w)$ satisfying
\[
 H_g(t,0)=F_g^{\rm orb}(t),\qquad H_g(t,\bar t)=F_g^{\rm BT}(t,\bar t).
\]
This gives a real analytic extension on the orbifold with value
$F_g^{\rm orb}(0)$ at Fermat.

\subsection{The algebraic splitting and the holomorphic ambiguity}
\label{subsec:mirror-ambiguity}

The holomorphic ambiguity in the BCOV equations depends on the
choice of propagators \cite[\S7.2]{BCOV}, \cite[(2.29)--(2.30)]{YY},
\cite[(3.54)--(3.55)]{HKQ}. We fix this choice by comparing the
Blanc--To\"en splitting with an algebraic splitting on $\PP^1_t$.
Here equivariance refers to $t\mapsto\zeta t$, $\zeta^5=1$.
We write $F^p=F^p\mathcal H^3$ and evaluate flags in the $t$-coordinate.

\Needspace{8\baselineskip}
\begin{proposition}\label{prop:mirror-algebraic-splitting}
There is a unique equivariant algebraic symplectic splitting $s^{\mathrm{alg}}$ of the
extended Hodge filtration whose Lagrangian complement $U_1$ to $F^2$
satisfies
\[
 V\subset U_1(1),\qquad \dim\bigl(U_1(\infty)\cap W_2\bigr)=1 .
\]
Here $V$ is the conifold vanishing line and $W_2$ is the weight plane at
large complex structure. At Fermat, $s^{\mathrm{alg}}$ agrees with the Hodge decomposition.
\end{proposition}

\begin{proof}
By \cite[Lemmas~7.4--7.5]{ST} we need a complement to $F^3$ in
$F^2$ and a Lagrangian complement $U_1$ to $F^2$. Put
$\nabla_t=\nabla_{\partial_t}$ and $\Delta=1-5^5z=1-t^{-5}$.
Using $\nabla_{z\partial_z}=-(t/5)\nabla_t$ and
$\eta^{\mathrm{PF}}=-5t\,\eta^{\mathrm{res}}$, we obtain the invariant sections
\begin{equation}\label{eq:mirror-second-lift}
 e=(\nabla_{z\partial_z}+\tfrac15)\eta^{\mathrm{PF}}=t^2\nabla_t\eta^{\mathrm{res}},\qquad
 q=\Delta(\nabla_{z\partial_z}+\tfrac25)e=-\tfrac15t^3\Delta\,\nabla_t^2\eta^{\mathrm{res}} .
\end{equation}
The classes of $\eta^{\mathrm{PF}},e,q$ in the successive graded lines
of indices $3,2,1$ have divisors $[0],2[0],-2[0]$, respectively,
by the residue recurrence and boundary orders in
\cite[Remark~3.16, Lemma~3.17 and Theorems~4.5, 4.8]{EFM}.
The lifts are regular away from Fermat by logarithmicity, since the
nodal residues kill the top line and $\Delta$ cancels the pole of $\nabla_{z\partial_z}e$.
At Fermat their orders follow from the displayed formulas. In particular
$q(1)$ spans the residue image $V$.

Since $e$ and $[e]$ vanish to the same order at Fermat,
$[e]\mapsto e$ splits $F^2$ as $\OO(1)\oplus\OO(2)$.
This splitting is unique since $H^0(\OO(-1))=0$.
By polarization the Lagrangian complements form a torsor under
$\Sym^2 F^2=\OO(2)\oplus\OO(3)\oplus\OO(4)$.
Its $H^1$ vanishes, and averaging gives an equivariant complement.
In the frame $(\eta^{\mathrm{PF}})^2,\eta^{\mathrm{PF}}e,e^2$ the
coefficients of an equivariant translation are constant. Indeed,
they can have poles only at Fermat, of order at most four, and
invariance forces each order to be divisible by five. Hence evaluation
at infinity identifies equivariant complements with Lagrangian
complements in that fiber.

The lift of $[q]$ in $U_1$ is $q+a\eta^{\mathrm{PF}}+be$, with
$a,b$ constant by the same argument (their pole orders are at most
three and four). Thus $V\subset U_1(1)$ is equivalent to $a=b=0$,
or to $q(\infty)\in U_1(\infty)$.
Put $v_j=\left.(\nabla_{z\partial_z})^j\eta^{\mathrm{PF}}\right|_{t=\infty}$.
By \cite[Lemma~4.3]{EFM},
$W_2=\langle v_2,v_3\rangle$. Skew-adjointness of the residue gives
\[
 q(\infty)=v_2+\tfrac35v_1+\tfrac{2}{25}v_0,\qquad
 Q(q(\infty),v_2)=-\tfrac35 Q(v_0,v_3)\ne0 .
\]
Consequently the unique possible plane is
$\C q(\infty)+(W_2\cap q(\infty)^\perp)$.
It is isotropic and projects isomorphically onto the quotient by
$F^2(\infty)$, since $q(\infty)$ projects to $[v_2]$ and the second
line differs from $\C v_2$. At Fermat the assertion follows from the
distinct characters in the preceding subsection.
\end{proof}

\Needspace{7\baselineskip}
\begin{definition}[CEI in the algebraic splitting]\label{def:canonical-holomorphic-anomaly}
Use the splitting $s^{\mathrm{alg}}$ of
Proposition~\ref{prop:mirror-algebraic-splitting} in middle cohomology
and the diagonal splitting in the other degrees. For $g\ge0$, $n\ge1$, and
$2g-2+n>0$, $f_{g,n}$ denotes
the marked scalar correlator in this splitting with volume
form $\eta^{\mathrm{res}}$.
For $g\ge2$ the vacuum in this frame is
\[
 f_g=\frac{f_{g,1}([\eta^{\mathrm{res}}]\psi)}{2g-2}.
\]
\end{definition}

For a tangent vector $\xi$ on the smooth base, evaluate the genus-one
one-point function on the primary insertion
\[
 f_{1,1}(\xi)
   =\big\langle[\nabla_\xi\eta^{\mathrm{res}}]\big\rangle^{\eta^{\mathrm{res}},s^{\mathrm{alg}}}_{1,1},
 \qquad [\nabla_\xi\eta^{\mathrm{res}}]\in\Gr_F^2\mathcal H^3 .
\]
Since the splitting, frame and connection are algebraic, $f_g$ and
$f_{1,1}$ are a rational function and a rational differential on
$\PP^1_t$. They are regular on the smooth finite locus by
Lemma~\ref{lem:smooth-specialization}.

\begin{proposition}[The genus-one differential]\label{prop:mirror-genus-one}
In the splitting $s^{\mathrm{alg}}$, the primary differential is
\begin{equation}\label{eq:algebraic-one-point}
 f_{1,1}=-\frac{1}{12}\,d\log\!\left(\frac{z-5^{-5}}{z}\right)
         =-\frac{1}{12}\,d\log(1-t^5).
\end{equation}
\end{proposition}

\begin{proof}
The primary differential is independent of the volume frame by
homogeneity \cite[\S\S1.1--1.2]{ST}. It descends to the $z$-line and
is regular at Fermat, since an invariant regular differential there
has the form $t^4h(t^5)\,dt$. At $z=0$ the logarithmic derivative of
the period-one frame is regular in the Hodge lattice, so
Theorem~\ref{th:main-semistable} allows at most a simple pole.

At $t=1$ extend the limiting algebraic flag by parallel transport.
It is monodromy-stable since $V\subset U_1(1)\subset V^\perp$.
Denote this flat splitting by $s^{\rm flat}$ and choose a cycle
$\gamma_{\rm flat}$ dual to a generator of $U_0(1)$. Put
\[
 \rho=\int_{\gamma_{\rm flat}}\eta^{\mathrm{res}},\qquad
 \rho(1)=1,\qquad \Omega=\eta^{\mathrm{res}}/\rho,\qquad
 x=\int_\delta\Omega .
\]
Corollary~\ref{cor:genus-one-residue} gives
$f^{\rm flat}_{1,1}=(-1/(12x)+O(1))\,dx$.
The two splittings agree modulo $x$. In the one-point Givental formula
\cite[Proposition~6.13]{CT}, \cite[\S7.3.2]{ST}, the leg correction is
therefore a regular dilaton term. The $O(x)$ loop tensor cancels the
possible simple pole of the three-point vertex by
Lemma~\ref{lem:conifold-vertex-bound}. Since the cover is unramified
at $t=1$, the residue of $f_{1,1}$ at $z=5^{-5}$ is $-1/12$.
The residue theorem gives $1/12$ at $z=0$. Subtracting the right-hand
side of \eqref{eq:algebraic-one-point} leaves a holomorphic differential
on $\PP^1_z$, hence zero.
\end{proof}

\smallskip
\noindent\emph{The genus-one primitive.}
In the residue frame, set
\[
 K=-\log\bigl(iQ(\eta^{\mathrm{res}},\overline{\eta^{\mathrm{res}}})\bigr),\qquad
 G=\partial_t\partial_{\bar t}K,\qquad
 \Gamma=\partial_t\log G,
\]
with $iQ(\eta^{\mathrm{res}},\overline{\eta^{\mathrm{res}}})>0$. We claim that the primary differential in
the complex-conjugate splitting is
\[
 f^{\rm BT}_{1,1}=f_{1,1}
    +\partial\!\left(\tfrac{19}{3}K+\tfrac12\log G\right).
\]
By \eqref{eq:mirror-second-lift}, $\nabla_t\eta^{\mathrm{res}}$ and
$\nabla_t^2\eta^{\mathrm{res}}$ are the algebraic lifts of their
classes in $\Gr_F^2$ and $\Gr_F^1$, respectively.
The Hodge lift of $[\nabla_t\eta^{\mathrm{res}}]$ is $\alpha=\nabla_t\eta^{\mathrm{res}}+(\partial_t K)\eta^{\mathrm{res}}$.
Its squared norm is $e^{-K}G$, so the $(2,1)$ component of
$\nabla_t\alpha$ is $(\Gamma-\partial_t K)\alpha$. Thus for
$S=(\widetilde s^{\rm alg})^{-1}\widetilde s^{\rm BT}$,
\[
 S_1[\nabla_t\eta^{\mathrm{res}}]=(\partial_t K)[\eta^{\mathrm{res}}],\qquad
 S_1[\nabla_t^2\eta^{\mathrm{res}}]=(2\partial_t K-\Gamma)[\nabla_t\eta^{\mathrm{res}}].
\]

For the primary three-point functions we have \cite[\S7.4.2, after (7.18)]{ST}
\[
 \big\langle[\eta^{\mathrm{res}}],[\nabla_t^2\eta^{\mathrm{res}}],[\nabla_t\eta^{\mathrm{res}}]\big\rangle_{0,3}
 =\mu([\nabla_t^2\eta^{\mathrm{res}}],[\nabla_t\eta^{\mathrm{res}}])
 =\big\langle[\nabla_t\eta^{\mathrm{res}}]^3\big\rangle_{0,3}.
\]
To check the sign in the second equality, apply the divisor equation
in a local flat opposite to
$\langle[\eta^{\mathrm{res}}],[\nabla_t\eta^{\mathrm{res}}]\psi,[\nabla_t\eta^{\mathrm{res}}]\rangle_{0,3}=0$.
The string equation reduces the four-point function to the cubic.
The correction term gives the pairing since
$\nabla_t^{s,+}([\nabla_t\eta^{\mathrm{res}}]\psi)=-[\nabla_t^2\eta^{\mathrm{res}}]$ modulo descendants
\cite[Theorems~5.1 and~6.5]{ST}.

With the signs of Section~\ref{subsec:graph-formula}, the term
$-(\partial_t K)[\eta^{\mathrm{res}}]\psi$ in $S(-\psi)[\nabla_t\eta^{\mathrm{res}}]$ contributes
$\tfrac{\chi}{24}\partial_t K$ by
Corollary~\ref{cor:genus-one-residue} and its proof. The loop contracts
the primary three-point tensor with $-\tfrac12 S_1M^{-1}$.
Since $\chi(X_t)=200$ \cite[Lemma~3.4]{EFM}, the total correction
to the coefficient of $dt$ is
\[
 \frac{200}{24}\partial_t K
 -\frac12\bigl(2\partial_t K+(2\partial_t K-\Gamma)\bigr)
 =\frac{19}{3}\partial_t K+\frac12\Gamma.
\]

The rational term \eqref{eq:algebraic-one-point} agrees with the
function proposed in \cite[\S7.4.3]{ST}. The primitive given there
after (7.19) uses $\tfrac{31}{3}K-\tfrac12\log G$, corresponding to the
opposite loop sign. In a common frame the difference of the two
differentials is $\partial(\log G-4K)$, which is nonholomorphic
since $\partial_{\bar t}\Gamma\le2G$ by special geometry
\cite[(2.19), (2.23)]{YY} (their Christoffel symbol is $-\Gamma$).
Separately, using $\eta^{\mathrm{PF}}=-5t\,\eta^{\mathrm{res}}$ in that primitive replaces
$K$ by $K-\log|5t|^2$ and subtracts $\tfrac{31}{3}\,dt/t$.

\Needspace{10\baselineskip}
\begin{proposition}[The genus-two vacuum]\label{prop:mirror-genus-two}
In the residue frame $\eta^{\mathrm{res}}$ of
Definition~\ref{def:canonical-holomorphic-anomaly}, the genus-two vacuum
has the form
\begin{equation}\label{eq:algebraic-genus-two}
 f_2(t)=\frac{t^2\bigl(A+B t^5+C t^{10}\bigr)}{(1-t^5)^2}.
\end{equation}
Let $a_2^{\rm flat}$ be the coefficient of $x^{-2}$ in the flat
vacuum for the splitting and period-one frame used in the proof of
Proposition~\ref{prop:mirror-genus-one}. This coefficient and the
constant term $F_2^W(0)$ in the monodromy weight splitting uniquely
determine $A,B,C$ by the linear system
\begin{equation}\label{eq:genus-two-system}
 \renewcommand{\arraystretch}{1.65}
 \frac{1}{25}
 \begin{pmatrix}
  1&1&1\\
  -3&2&7\\
  0&0&1
 \end{pmatrix}
 \begin{pmatrix} A\\ B\\ C\end{pmatrix}
 =
 \begin{pmatrix}
  \tfrac{5^5}{(2\pi i)^4}\,a_2^{\rm flat}\\
  -\tfrac{11\cdot 5^5}{288}\\
  F_2^W(0)-\tfrac{91\cdot 5^5}{21600}
 \end{pmatrix}.
\end{equation}
The first two rows compare the double and simple poles at the conifold.
The third compares the two splittings at large complex structure.
\end{proposition}

\begin{proof}
Use $\rho,\Omega,x$ and $s^{\rm flat}$ from the proof of
Proposition~\ref{prop:mirror-genus-one}. Since $s^{\rm flat}$ and $s^{\rm alg}$
agree at $x=0$, a graph with $m$ edges contributes $O(x^{m-2})$ by
Proposition~\ref{prop:change-of-splitting} and Lemma~\ref{lem:conifold-vertex-bound}.
Thus $f_2/(25t^2)$ is rational in $t^5$ with at most a double pole
at $t^5=1$. It is regular at infinity by Theorem~\ref{th:main-semistable}
and at Fermat by equivariance and regularity of $f_2$. These bounds give
\eqref{eq:algebraic-genus-two} as in \cite[(7.5)]{BCOV} and
\cite[(2.30)]{YY}.

\smallskip
\noindent\emph{The conifold.}
Put $\xi=t-1$ and $\lambda=x'(1)$. Converting the period
expansions of \cite[(2.9), (3.3)]{COGP} and \cite[Example~1.3]{CGYZ}
from $\eta^{\mathrm{PF}}$ to $\eta^{\mathrm{res}}$ gives
\[
 \rho x=\lambda(\xi-\tfrac12\xi^2)+O(\xi^3),\qquad
 \lambda^2=(2\pi i)^4/5^5 .
\]
The period pairing of Candelas et al.~\cite[(4.1)--(4.2)]{COGP} is
$-Q$ in our convention. By Griffiths transversality their Yukawa coupling
\cite[(4.4), (4.6)]{COGP} is $Q(\nabla_t\eta^{\mathrm{PF}},\nabla_t^2\eta^{\mathrm{PF}})$.
The change of frame contributes $(5t)^{-2}$ and the Mukai trace
contributes $(2\pi i)^{-3}$ \cite[(1), Theorem~0.1(1)]{TuComparison}.
Thus, using \eqref{eq:mirror-second-lift}, we obtain
\[
 \mu([\nabla_t\eta^{\mathrm{res}}],[\nabla_t^2\eta^{\mathrm{res}}])
 =\frac{1}{5^4(1-t^5)},\qquad
 \mu([e],[q])=5^{-5}.
\]

For $q$ in \eqref{eq:mirror-second-lift}, the flat lift of $[q]$ has
zero periods on $\gamma_{\rm flat}$ and $\delta$. Hence for
$S=(\widetilde s^{\rm flat})^{-1}\widetilde s^{\rm alg}$ the
coefficient of $[\nabla_{\partial_x}\Omega]$ in $S_1[q]$ is
\[
 \int_\delta q-x\int_{\gamma_{\rm flat}}q
 =-\tfrac15t^3\Delta\bigl(\partial_t^2(\rho x)-x\partial_t^2\rho\bigr)
 =x+O(x^2).
\]
Since $[e](1)=\lambda[\nabla_{\partial_x}\Omega](1)$, the coefficient of
$[\nabla_{\partial_x}\Omega]^{\otimes2}$ in $\mathcal P_{00}=S_1M^{-1}$
is $p_1x+O(x^2)$ with $p_1/\lambda=5^5$.
By Corollary~\ref{cor:gap} and Lemma~\ref{lem:conifold-vertex-bound},
only the two one-edge contractions with primary divisors affect
the simple pole.
With $f^{\rm flat}_{1,1}=r(x)\,dx$ and $r(x)=-1/(12x)+O(1)$
by Corollary~\ref{cor:genus-one-residue}, they give
\begin{equation}\label{eq:algebraic-two-conifold}
 \rho^2 f_2=\frac{a_2^{\rm flat}}{x^2}
 +\frac{p_1 x}{2}\bigl(r(x)^2-r'(x)\bigr)+O(1)
 =\frac{a_2^{\rm flat}}{x^2}-\frac{11\cdot5^5\lambda}{288x}+O(1).
\end{equation}
The first two rows of \eqref{eq:genus-two-system} follow by comparing
$(\rho x)^2 f_2$ modulo $\xi^2$ in \eqref{eq:algebraic-genus-two} and
\eqref{eq:algebraic-two-conifold}.

\smallskip
\noindent\emph{Large complex structure.}
In the period-one frame the algebraic vacuum is $I_0(z)^2f_2(t)/(25t^2)$,
with limit $C/25$. In the basis $[v_0],\ldots,[v_3]$ of the proof of
Proposition~\ref{prop:mirror-algebraic-splitting}, the weight splitting
lifts $[v_j]$ to $v_j$. The lifts $e(\infty),q(\infty)$ and the line
$W_2\cap U_1(\infty)=\C(v_3+\tfrac{2}{15}v_2)$ give
\[
 (\widetilde s^W)^{-1}\widetilde s^{\rm alg}
 =\begin{pmatrix}
  1&u/5&2u^2/25&2u^3/375\\
  0&1&3u/5&u^2/25\\
  0&0&1&u/5\\
  0&0&0&1
 \end{pmatrix},
 \qquad M_{ij}=5^{-5}\delta_{i+j,3}.
\]
At $z=0$ the string, dilaton and divisor equations
\cite[Theorems~3.5, 5.1 and 6.5, \S7.4.2]{ST} reduce the vertices in
the weight splitting to the unit pairing and the values
\[
 \langle[v_1]^3\rangle_{0,3}=5^{-5},\qquad
 \langle[v_0]\psi\rangle_{1,1}=-\tfrac{200}{24},\qquad
 \langle[v_1]\rangle_{1,1}
 =\tfrac1{12}-\tfrac15\cdot\tfrac{200}{24}+\tfrac12=-\tfrac{13}{12}.
\]
The last value follows from the residue in \eqref{eq:algebraic-one-point}
by undoing the leg and loop corrections as in the genus-one calculation.
The divisor equation gives $\langle[v_1]^4\rangle_{0,4}
=\langle[v_1]^2\rangle_{1,2}=0$ since $z\partial_z$ kills regular
functions at zero and the residue sends $v_1$ to $v_2$ in the opposite flag.

Apply the six contractions of Aganagic, Bouchard and Klemm
\cite[(2.11) and Fig.~1]{ABK} with the propagator of
Proposition~\ref{prop:change-of-splitting}. In genus two the graph sign
$(-1)^{b_1(G)}=\prod_v(-1)^{g(v)}$ amounts to negating each genus-one
vertex. In the order of their formula we obtain
\[
 5^{-5}\left(\frac C{25}-F_2^W(0)\right)
 =-\frac{37}{900}+\frac1{4320}-\frac1{120}-\frac3{50}
    +\frac3{40}+\frac3{100}=-\frac{91}{21600}.
\]
This proves the third row. The integer matrix in
\eqref{eq:genus-two-system} has determinant $5$, proving uniqueness.
\end{proof}

% Each entry gives the author's name, affiliation, postal address and email.
\newcommand{\affiliation}[4]{%
  \textsc{#1}\par
  #2\par
  #3\par
  Email: \texttt{#4}\par
}
\address{%
  \begin{minipage}{\linewidth}
    \normalfont\small\raggedright
    \setlength{\parindent}{0pt}%
    \setlength{\parskip}{0pt}%
    \affiliation{Andrei C\u ald\u araru}
      {Department of Mathematics, University of Wisconsin--Madison.}
      {480 Lincoln Drive, Madison, WI 53706-1388, USA.}
      {andreic@math.wisc.edu}
    \medskip
    \affiliation{Bohan Fang}
      {Beijing International Center for Mathematical Research, Peking University.}
      {5 Yiheyuan Road, Jingchunyuan Courtyard \#78, Haidian, Beijing 100871, China.}
      {bohanfang@gmail.com}
    \medskip
    \affiliation{Junwu Tu}
      {Institute of Mathematical Sciences, ShanghaiTech University.}
      {393 Middle Huaxia Road, Pudong New District, Shanghai, China, 201210.}
      {tujw@shanghaitech.edu.cn}
  \end{minipage}%
}
\end{document}